\pdfoutput=1
\documentclass[11pt,a4paper,twoside]{article}
\usepackage{amsfonts,amsmath,amssymb}
\usepackage{graphicx}
\usepackage[font=small]{caption}
\usepackage{theorem}
\usepackage{cite}
\usepackage{indentfirst}
\usepackage[T2A,T1]{fontenc}
\usepackage[utf8]{inputenc}
\usepackage[russian,english]{babel}

\newif\ifsubmission\submissiontrue
\ifsubmission\newcommand{\researchcontext}[1]{}\else\newcommand{\researchcontext}[1]{#1}\fi

\theorembodyfont{\sl}
\newtheorem{theorem}{Theorem}[section]
\newtheorem{lemma}[theorem]{Lemma}

\newtheorem{proposition}[theorem]{Proposition}
\newtheorem{remark}[theorem]{Remark}
\newenvironment{proof}[1][Proof]{\par\noindent\textit{#1.}\ }%
 {\hfill$\square$\par}
\numberwithin{equation}{section}

\newcommand{\R}{\mathbb R}
\newcommand{\N}{\mathbb N}
\newcommand{\Eall}{\mathcal E_{\rm all}}
\newcommand{\Ediag}{\mathcal E_{\rm diag}}

\makeatletter
\renewenvironment{thebibliography}[1]
 {\section*{\centerline{\rm\bfseries References}}%
 \@mkboth{\MakeUppercase\refname}{\MakeUppercase\refname}%
 \list{\@biblabel{\@arabic\c@enumiv}}%
 {\settowidth\labelwidth{\@biblabel{#1}}%
 \leftmargin\labelwidth \advance\leftmargin\labelsep
 \@openbib@code \usecounter{enumiv}%
 \let\p@enumiv\@empty \renewcommand\theenumiv{\@arabic\c@enumiv}}%
 \sloppy \clubpenalty4000 \@clubpenalty\clubpenalty \widowpenalty4000%
 \sfcode`\.\@m \setlength{\itemsep}{-0.1cm}}
 {\def\@noitemerr{\@latex@warning{Empty `thebibliography' environment}}\endlist}
\renewcommand{\@biblabel}[1]{#1.}
\makeatother

\makeatletter\def\@lbibitem[#1]#2{\@bibitem{#2}}\makeatother
\begin{document}
\begin{center}
\textbf{Recovery of derivatives from noisy Fourier--Hermite coefficients\\[2pt]Phase diagram and
information complexity}
\end{center}
\vspace*{4mm}
\centerline{\textsc {S.\,G.\,Solodky $\!\!{}^{\dag}$, Y.\,A.\,Volynets $\!\!{}^{\ddag}$}}
\vspace*{2mm}
\centerline{$\!\!{}^{\dag}\!\!$ Institute of Mathematics, National Academy of Sciences of Ukraine, Kyiv}
\centerline{$\!\!{}^{\ddag}\!\!$ National University of Kyiv-Mohyla Academy, Kyiv, Ukraine}
\vspace*{4mm}

\begin{abstract}
\begin{center}
\parbox{\dimexpr\textwidth-24mm}{\small We study optimal recovery of the derivative of order $r$ of
functions in the weighted class $W_s^\mu$ in the weighted uniform norm on the real line from
Fourier--Hermite coefficients perturbed in $\ell_p$. Throughout the $(p,s)$ plane, including the
critical lines $p=4/3$ and $s=4/3$, under the assumption $\mu>r/2+\max\{3/4-1/s,\,1/4-1/(3s)\}$, we
determine the sharp orders of the error for finite diagonal methods and for unrestricted recovery, give
a sufficient condition for methods in $\mathcal S^\theta$ to attain the diagonal order, and identify
where the two orders coincide. For every $1\le p,s\le\infty$ we construct an explicit linear method
attaining the minimax order. We prove that an initial segment of the series is order-optimal when only
finitely many coefficients are available and determine the sharp order of the smallest number of
coefficients needed to achieve minimax accuracy.}
\end{center}
\end{abstract}

\vspace*{3mm}

\vspace*{3mm}


\vspace*{6mm}

\section{Introduction}

We consider recovery of derivatives of a function on the real line from its noisy Fourier--Hermite
coefficients. This problem arises in numerical differentiation of Hermite function expansions (see,
e.g., \cite{ZhaoLiu2011,Zhao2021}), statistical estimation of density derivatives in the Hermite basis
\cite{ComteDuvalSacko2020}, and stable summation of orthogonal series with perturbed coefficients
\cite{MathePereverzev2002}. For exact coefficients, asymptotic estimates for approximation of
differentiable functions by Fourier--Hermite partial sums were obtained in \cite{AbilovAgahanov1969}.
The authors of \cite{AmatoDeFeis1998} studied regularized recovery from finitely many Fourier--Hermite
coefficients with independent Gaussian noise, bounding the expected squared error relative to the exact
finite projection in $L_2(w)$. Optimal recovery of functions and derivatives from inaccurate spectral
data for the Fourier transform and periodic Fourier coefficients was developed in
\cite{Osipenko1996,MagarilOsipenko2002,MagarilOsipenko2003,MagarilOsipenko2012}. For the trigonometric
and Chebyshev bases, the studies \cite{SolodkyStasyuk2023,SemenovaSolodky2026} give minimax errors and information
complexity under deterministic perturbations. For Legendre series, \cite{Kyselov2025} analyzes
truncation for derivative recovery from noisy coefficients and gives uniform and integral error bounds.
On the real line, Hermite polynomial truncation for $2\le p,s\le\infty$ was studied in
\cite{KyselovSolodkyHermite2026}, which gives sharp orders of error and information complexity in the
$L_2(\mathbb R)$ norm of $(f^{(r)}-A(y))\sqrt w$. Here we use the uniform norm. Our work continues
studies of regularized summation of Fourier--Laguerre series \cite{SolodkyVolynets2026}, numerical
differentiation on the half-line \cite{DifLagManuscript}, and differentiation and summation with
Chebyshev weights \cite{SemenovaSolodky2026}. For the Hermite basis we previously studied recovery of
the function itself by diagonal methods in \cite{HerMinCompanion} and unrestricted recovery and
information complexity in \cite{HerRecCompanion}. Here we recover $f^{(r)}$ in the weighted uniform
norm on the real line with deterministic coefficient errors measured in $\ell_p$. We use the estimates
for Hermite functions and blocks from \cite{HerMinCompanion} directly. We adapt the estimate of
\cite{HerRecCompanion} for the region $x^2>2k+1$, where the Hermite function $h_k$ decays
exponentially, to the required index range in Section~\ref{sec:herder-localization}. Identity
\eqref{eq:herder-derivative-identity} transfers the function estimates to derivatives with a factor
$a_{k,r}\asymp k^{r/2}$. We then derive sharp bounds for the noise kernel and the remainder of the
differentiated series, compare diagonal and general methods, and determine the information complexity.

Hermite functions behave differently in the oscillatory region and near a turning point.
Differentiation also shifts the index and multiplies each coefficient by a growing factor. The noise
exponent $p$ and the smoothness class exponent $s$ are both critical at $4/3$ (the conjugate exponent
$4$ is already critical for the norms $\|h_n\|_{L_q(\R)}$, see \cite[Lemma~1]{Markett1984}). The
resulting phase diagram has four regions, two critical lines and one doubly critical point. We
determine the sharp orders of the minimax error, identify where the best diagonal method attains them,
and find the order of the minimum number of coefficients. A finite diagonal method recovers the
derivative by a finite sum with prescribed real multipliers on the data coefficients.

Section~\ref{prelim} introduces the notation and preliminaries.
Sections~\ref{sec:herder-derivative-identity}--\ref{sec:herder-tail-law} give the normalization and
estimates needed for derivative recovery. Section~\ref{sec:diagonal} treats diagonal methods and
Sections~\ref{sec:all-map} and~\ref{sec:finite-information} deal with unrestricted minimax error and
finite information. For the case covered by Remark~\ref{rem:exact-l1-l2-threshold} ($s=1$ and $p=2$),
we give the exact radius for a fixed finite set of observations and a linear method attaining it.
Section~\ref{sec:explicit-method} defines the explicit linear method. Section~\ref{sec:herder-numerics}
illustrates recovery of the first and second derivatives numerically. Appendix~\ref{app:allmap-upper}
proves Lemma~\ref{lem:allmap-upper}.

\paragraph{Terminology.}
The \emph{turning points} of the Hermite function $h_k$ are $x=\pm\sqrt{2k+1}$. For fixed sufficiently
large $C>0$, the \emph{oscillatory region} is given by $x^2<2k+1-C(k+1)^{1/3}$. The \emph{turning point
region} is the band $|x^2-(2k+1)|\le C(k+1)^{1/3}$. Above this band the absolute value of the function
decays exponentially. An \emph{envelope} is an upper bound for $|h_k(x)|$ depending on $x$ and $k$. We
use the partition \eqref{eq:herder-regional-partition} in Section~\ref{sec:herder-localization}. The
\emph{noise kernel} controls the amplification of coefficient errors in derivative recovery. The
\emph{critical values} $p=4/3$ and $s=4/3$ at which the orders of the block estimates change define two
lines in the phase diagram.

\section{Problem formulation and notation}\label{prelim}

We first specify the normalization and the function class, then the data and the error criterion. Let
\[
  w(x)=e^{-x^2},\qquad
  H_k(x)=(-1)^k e^{x^2}\frac{d^k}{dx^k}e^{-x^2},\qquad
  P_k(x)=\frac{H_k(x)}{(2^k k!\sqrt\pi)^{1/2}}
\]
and
\[
  h_k(x)=P_k(x)\sqrt{w(x)}
        =\frac{H_k(x)e^{-x^2/2}}{(2^k k!\sqrt\pi)^{1/2}}.
\]
The space $L_2(w)$ consists of all measurable functions satisfying
\[\|f\|_{L_2(w)}=(\int_{\mathbb
R}|f(x)|^2w(x)\,dx)^{1/2}<\infty.\]
The norm in $L_2(\mathbb R)$ is defined by the same integral without the
weight. We identify functions that agree almost everywhere. For continuous functions on $\mathbb R$ we
use the uniform norm $\|g\|_\infty=\sup_{x\in\mathbb R}|g(x)|$, with value $+\infty$ for unbounded
functions. Thus $\{P_k\}_{k\ge0}$ is orthonormal in $L_2(w)$ and $\{h_k\}_{k\ge0}$ is orthonormal in
$L_2(\mathbb R)$. For $f\in L_2(w)$ put
\[
 f_k=\int_{\mathbb R}f(x)P_k(x)w(x)\,dx,
 \qquad
 S_N f=\sum_{k=0}^N f_k P_k .
\]

\paragraph{Function class and observations.}
We describe smoothness by coefficient decay. For $1\le s\le\infty$ and $\mu>0$ define
\begin{equation}
\label{eq:herder-smoothness-class}
 W_s^\mu=\left\{f\in L_2(w):\
 \bigl\|(\langle k\rangle^\mu f_k)_{k\ge0}\bigr\|_{\ell_s}\le1\right\},
  \qquad
 \langle k\rangle=k+1 .
\end{equation}
The parameters $\mu$ and $s$ constrain the coefficients. Fix an integer $r\ge1$. Under the condition
\[
 \mu>\frac r2+\max\Bigl\{\frac34-\frac1s,\ \frac14-\frac1{3s}\Bigr\}
\]
(equivalently, $\beta>0$ in the notation of the paragraph on growth and decay exponents, assumed
throughout), every $f\in W_s^\mu$ has a representative that is $r$ times continuously differentiable,
and the series $\sum_k f_k P_k^{(r)}\sqrt w$ converges to $f^{(r)}\sqrt w$ uniformly on $\mathbb R$
(Theorem~\ref{thm:herder-tail-law}). We observe $y_k=f_k+\xi_k$ with $\|\xi\|_{\ell_p}\le\delta$, $1\le
p\le\infty$. Here $p$ specifies the noise norm and $\delta$ the noise level. Throughout, $0<\delta<1$.
We measure the error in recovering $f^{(r)}$ on the whole line in the uniform norm with Gaussian
weight,
\[
 \bigl\|(f^{(r)}-A(y))\sqrt w\bigr\|_\infty .
\]
Let $C_w(\R)$ consist of the real-valued continuous functions on $\mathbb R$, denoted by
$g$, for which $\|g\sqrt w\|_\infty<\infty$. A \emph{recovery operator} is any mapping
$\psi:\ell_{\max\{p,2\}}\to C_w(\R)$. The \emph{information operator} $Gf=(f_k)_{k\ge0}$ maps $L_2(w)$
into $\ell_2$ since $\{P_k\}_{k\ge0}$ is a complete orthonormal system in $L_2(w)$. Let $\Psi$ denote
the set of methods $\psi G$. The definition of a method includes the specification of $\psi$ on the
entire data space.

\paragraph{Data space.}
The space $\ell_{\max\{p,2\}}$ accommodates both exact coefficients and noise, since
$Gf+\xi\in\ell_{\max\{p,2\}}$ for $\xi\in\ell_p$. The domain of $\psi$ matters here. For $p>2$ the
perturbed data may lie outside $\ell_2$. Two operators agreeing on the exact coefficients of all
functions in $L_2(w)$ may therefore act differently on noisy data. Equality of the compositions on
$L_2(w)$ does not imply equality of the errors.

We take the worst case over the function class and all admissible perturbations,
\begin{equation}
\label{eq:psi-error}
 e_\delta(W_s^\mu,\psi G,C_w(\R),\ell_p)
 =\sup_{f\in W_s^\mu}
 \sup_{\substack{\xi\in\ell_p\\ \|\xi\|_{\ell_p}\le\delta}}
 \bigl\|(f^{(r)}-\psi(Gf+\xi))\sqrt w\bigr\|_\infty ,
\end{equation}
and the best accuracy attainable from the entire coefficient sequence (full Galerkin information)
perturbed in $\ell_p$ is
\begin{equation}
\label{eq:psi-Eall}
 \Eall(\delta)=\inf_{\psi G\in\Psi}e_\delta(W_s^\mu,\psi G,C_w(\R),\ell_p) .
\end{equation}

\paragraph{Finite information and the number of coefficients.}
Let $\Omega\subset\N_0$ be finite, let $|\Omega|$ denote its cardinality, and let $P_\Omega$ be the
coordinate projection retaining the entries indexed by $\Omega$ and setting all others to zero. Put
$G_\Omega=P_\Omega G$. An algorithm based on $\Omega$ is a map $\psi G_\Omega$ with recovery operator
$\psi$. Its output is $\psi(G_\Omega f+P_\Omega\xi)$, so it uses precisely the $|\Omega|$ perturbed
coefficients indexed by $\Omega$. Denote the set of these algorithms by $\Psi_\Omega$. The minimum
error for a given $\Omega$ and the \emph{minimum radius of Galerkin information} are respectively
\begin{equation}
\label{eq:psi-radius}
 \mathcal E^{(r)}_\Omega(\delta)
 =\inf_{\psi G_\Omega\in\Psi_\Omega}
 e_\delta(W_s^\mu,\psi G_\Omega,C_w(\R),\ell_p),
 \qquad
 R^{(r)}_{N,\delta}=\inf_{|\Omega|\le N}\mathcal E^{(r)}_\Omega(\delta) .
\end{equation}
To compare finite and full information, fix an allowable factor $K>0$ multiplying the error
$\Eall(\delta)$. We define the information complexity by
\begin{equation}
\label{eq:psi-Nmin}
 N^{(r)}_{\min}(\delta;K)
 =\min\bigl\{N\ge2:\ R^{(r)}_{N,\delta}\le K\Eall(\delta)\bigr\} ,
\end{equation}
whenever the set on the right is nonempty. This is the smallest number of Fourier--Hermite coefficients
sufficient to achieve error at most $K\Eall(\delta)$.

The projection $P_\Omega$ is contractive in the data space $\ell_{\max\{p,2\}}$. Hence $\psi P_\Omega$
is a recovery operator and $\psi G_\Omega=(\psi P_\Omega)G\in\Psi$ has the same error
\eqref{eq:psi-error}. Thus any finite-information algorithm is also admissible for full information,
giving
\begin{equation}
\label{eq:psi-low}
 \Eall(\delta)\le R^{(r)}_{N,\delta} .
\end{equation}

We define finite diagonal methods and $\Ediag(\delta)$ in Section~\ref{sec:diagonal}.

\paragraph{Growth and decay exponents.}
The exponent $\alpha$ describes the power growth of noise amplification with the truncation index $N$,
while $\beta$ describes the power decay of the remainder. To account for differentiation and for the
transition between the two branches at $t=4/3$, put $R=r/2$, $\lambda=\mu-R$ and, for $1\le
t\le\infty$,
\[
 a(t)=\frac34-\frac1t,\qquad
 b(t)=\frac14-\frac1{3t}=\frac{a(t)}3,
 \qquad \chi(t)=\max\{a(t),b(t)\}.
\]
Thus $\chi(t)=a(t)$ for $t>4/3$, $\chi(4/3)=0$, and $\chi(t)=b(t)$ for $t<4/3$. Next set
\[
 \beta=\lambda-\chi(s),\qquad \alpha=R+\chi(p),
 \qquad u=\frac14\mathbf1_{\{s=4/3\}},\quad
 v=\frac14\mathbf1_{\{p=4/3\}}.
\]
Here $\mathbf1_{\{\cdot\}}$ is one if the condition in braces holds and zero otherwise. Thus $u=1/4$
for $s=4/3$ and $u=0$ for all other $s$, while $v=1/4$ for $p=4/3$ and $v=0$ for all other $p$. The
exponents $u$ and $v$ account for logarithmic factors on the critical lines $s=4/3$ and $p=4/3$. Put
$L_\delta=\log(\mathrm e/\delta)$. Throughout we assume
\[
 \beta=\lambda-\chi(s)>0,\qquad\text{i.e.,}\qquad \mu>R+\chi(s).
\]
Throughout this range $\alpha\ge5/12>0$, hence $\alpha+\beta>0$.
\paragraph{Norms and constants.}
The conjugate exponents $p/(p-1)$ and $s/(s-1)$ are $\infty$ for $p=1$ and $s=1$, respectively, and one
for $p=\infty$ and $s=\infty$, respectively. For a sequence $z=(z_k)$ we write $\|z\|_{\ell_t}=(\sum_k
|z_k|^t)^{1/t}$ when $1\le t<\infty$. For $t=\infty$ the norm $\|z\|_{\ell_\infty}$ is $\sup_k|z_k|$, a
maximum for a nonempty finite sequence. For a finite index set $F$, a vector $z=(z_k)_{k\in F}$ and
$1\le t\le\infty$ we use finite-dimensional duality
\begin{equation}\label{eq:finite-duality}
 \sup_{\|\varphi\|_{\ell_t}\le1}\Bigl|\sum_{k\in F}\varphi_{k}z_{k}\Bigr|=\|z\|_{\ell_{t/(t-1)}};
\end{equation}
with the supremum attained by a vector $\varphi$ supported on $F$. Constants $c,C>0$, including those
in two-sided bounds, may depend on $r,p,s,\mu$ and, in statements about $N^{(r)}_{\min}(\delta;K)$,
also on $K$. They are independent of $N$, $\delta$, $x$, $f$, $\xi$ and $\Omega$. For a fixed method in
$\mathcal S^\theta$ the constants may also depend on $\theta$ and $C(\nu)$. Minimax bounds are uniform
in the algorithm. Constants may vary from line to line. For positive quantities, $A\asymp B$ means
$cB\le A\le CB$. Subscripts, as in $A\asymp_{r,p}B$, indicate the parameters on which $c$ and $C$
depend.

\paragraph{Comparison of logarithms.}
When the number of coefficients is chosen as a power of the noise level we need to replace $\log N$ by
$L_\delta$. For real $N>0$, $\varepsilon>0$, $\zeta\in\mathbb R$ and $0<\gamma_1\le\gamma_2$, and all
sufficiently small $\delta$ (the threshold depends on the parameters),
\begin{equation}\label{eq:log-L}
 \log N\asymp L_\delta
 \quad\text{for}\quad
 \gamma_1\delta^{-\varepsilon}L_\delta^{\zeta}\le N\le\gamma_2\delta^{-\varepsilon}L_\delta^{\zeta},
\end{equation}
since $\log N=\varepsilon(L_\delta-1)+\zeta\log L_\delta+O(1)$ and $\log L_\delta=o(L_\delta)$.
Independently of any smallness condition, if $N>0$, $0<\delta<1$ and $\log
N\ge\varepsilon\log(1/\delta)$, then
\begin{equation}\label{eq:log-L-below}
 \log(\mathrm eN)\ge\min\{1,\varepsilon\}L_\delta,
\end{equation}
since $1+a(L-1)\ge\min\{1,a\}L$ for $a>0$ and $L\ge1$.

\section{Derivative identity and normalization}\label{sec:herder-derivative-identity}

\begin{lemma}[exact derivative identity]\label{lem:herder-derivative-identity}
For integers \(r\ge1\) and \(k\ge r\),
\begin{equation}
\label{eq:herder-derivative-identity}
  P_k^{(r)}(x)\sqrt{w(x)}
  =a_{k,r}h_{k-r}(x),
  \qquad
  a_{k,r}:=2^{r/2}\sqrt{\frac{k!}{(k-r)!}}.
\end{equation}
The factor \(a_{k,r}\) is positive and for \(n=k-r\)
\begin{equation}
\label{eq:herder-factorial-comparison}
  2^{r/2}\langle n\rangle^{R}
  \le a_{k,r}\le
  (2r)^{R}\langle n\rangle^{R};
\end{equation}
in particular, \(a_{k,r}\asymp_r\langle n\rangle^{R}\) for all \(k\ge r\).
\end{lemma}

\begin{proof}
Applying the first equality in \cite[(5.5.10)]{Szego} repeatedly, $r$ times for $k\ge r$, with the
normalization in \cite[(5.5.1)]{Szego}, gives \eqref{eq:herder-derivative-identity}. For $n=k-r\ge0$ we
have $a_{k,r}^2=2^r\prod_{j=1}^r(n+j)$. Since $n+1\le n+j\le r(n+1)$, we obtain
\eqref{eq:herder-factorial-comparison} with both stated constants and positivity of the factor.
\end{proof}

\section{Localization in the oscillatory and turning point regions}\label{sec:herder-localization}

To bound the error we need to know how many Hermite functions $h_k$ in a single block $M\le k<2M$ can
be large at the same point. Their behavior depends on the position of $x$ relative to the turning
point. Amplitude and phase matter in the oscillatory region, the number of indices matters in the
transition band, and exponential decay takes over beyond it. These three regions yield upper and lower
block bounds. We trace the logarithmic factor in the critical case separately. Set $$
m=\lfloor x^2/2\rfloor.
$$ For fixed $x$, the index $m$ locates the transition band among the indices $k$.

\paragraph{Envelopes.}
The pointwise estimate \cite[Lemma~4.1\,(i)]{HerMinCompanion} gives, with an absolute constant \(C\),
\begin{equation}
\label{eq:herder-env}
 |h_k(x)|\le C\bigl((2k+1)^{1/3}+|x^2-2k-1|\bigr)^{-1/4},
 \qquad x\in\mathbb R,\quad k\ge0,
\end{equation}
and in particular \cite[(4.2)]{HerMinCompanion} gives
\begin{equation}
\label{eq:herder-turning-cap}
  |h_k(x)|\le C(k+1)^{-1/12},
  \qquad k\ge0,\quad x\in\mathbb R .
\end{equation}
Put $t=x^2/2$. By \cite[Lemma~4.1, (E3)]{HerRecCompanion}, for $t\ge8$ and integers $0\le k<t$ we have
$|h_k(x)|\le Ct^{-1/12}\exp[-c((t-k)/t^{1/3})^{3/2}]$. If $m=\lfloor t\rfloor\ge8$ and $k\le m-1$, then
$t\ge k+1$ and $(t-k)/t^{1/3}\ge(m-k)/(m+1)^{1/3}\ge(8/9)^{1/3}(m-k)/m^{1/3}$. For $1\le m<8$ the
required estimate follows from \eqref{eq:herder-turning-cap} since $((m-k)/m^{1/3})^{3/2}\le m<8$.
Adjusting $C,c>0$ gives
\begin{equation}
\label{eq:herder-forbidden-envelope}
  |h_k(x)|
  \le C(k+1)^{-1/12}
  \exp\!\left[-c\left(\frac{m-k}{m^{1/3}}\right)^{3/2}\right],
  \qquad x\in\mathbb R,\quad m\ge k+1.
\end{equation}

The regions
\begin{equation}
\label{eq:herder-regional-partition}
 2k-x^2\ge3k^{1/3},\qquad -2<2k-x^2<3k^{1/3},\qquad 2k-x^2\le-2
\end{equation}
are disjoint and exhaust all pairs \((k,x)\). For large $k$ the first lies in the oscillatory region,
where $x^2$ is below $2k$ by at least $3k^{1/3}$. The second lies near the turning point, where
$|x^2-2k|$ is bounded by a constant times $k^{1/3}+1$. In the third region, $x^2\ge2k+2$, hence $k\le
m-1$, and we use the exponential envelope \eqref{eq:herder-forbidden-envelope}. In the transition band,
\(2m\le x^2<2m+2\) gives
\[
 -1<k-m<1+\tfrac32k^{1/3},
\]
whence \(k\le C(m+1)\) and \(|k-m|\le C(m^{1/3}+1)\). Thus the band contains at most \(C(m^{1/3}+1)\) indices.

\paragraph{Sum of fourth powers.}
The critical value $s=4/3$ has conjugate exponent $s/(s-1)=4$. The block norms then take the form
$\bigl(\sum_k|h_k(x)|^4\bigr)^{1/4}$, so we need a lower bound on the sum of the fourth powers
$|h_k(x)|^4$. The envelope \eqref{eq:herder-env} bounds the amplitude $|h_k(x)|$ from above. A lower
bound must account for both the size of $|h_k(x)|$ and the length of the intervals on which it is
substantial. We therefore average in $x$. The integral $\int_{\R}|h_n|^4$ has sharp order $n^{-1/2}\log
n$ by \cite[Lemma~1]{Markett1984}, and almost all its mass lies in $|x|\le C\sqrt n$. Summing over $n$
in a block and dividing by the interval length gives a point where the sum of fourth powers is at least
$c\log M$. The next proof gives the details.

\begin{lemma}[dense index set]\label{lem:dense-shell}
Let $1\le q\le\infty$, $s=q/(q-1)$, $E\subset[M,3M]\cap\mathbb N$ and $|E|\ge M$. For all sufficiently
large integers $M$,
\[
 \sup_{x\in\mathbb R}\left(\sum_{n\in E}|h_n(x)|^q\right)^{1/q}
 \ge c_q\,M^{\chi(s)}(\log M)^{u},
\]
where for $q=\infty$ the left-hand side is $\sup_{x\in\mathbb R}\max_{n\in E}|h_n(x)|$.
\end{lemma}

\emph{Proof idea.} We seek a point where many of the functions $h_n$, $n\in E$, are simultaneously
large. For $q<4$ we use the point in \cite[Lemma~5.1\,(i)]{HerMinCompanion} where all $|h_n|\ge
cM^{-1/4}$. For $q>4$ we use a point near a turning point where at least $cM^{1/3}$ functions have
absolute value at least $cM^{-1/12}$. For $q=4$ we average the sum of fourth powers in $x$ as described
above.

\begin{proof}
By nonnegativity we may replace $E$ by a subset $E'\subset[M,3M]$ with $M$ elements. For large $M$ this
set satisfies the hypothesis of \cite[Lemma~5.1]{HerMinCompanion}.

For $q<4$, by \cite[Lemma~5.1\,(i)]{HerMinCompanion} there is a point where all $M$ terms $|h_n|^q$ are
at least $cM^{-q/4}$, giving $M^{1/q-1/4}=M^{a(s)}$. For $4<q\le\infty$, by
\cite[Lemma~5.1\,(ii)]{HerMinCompanion} there is a point where at least $cM^{1/3}$ functions $h_n$,
$n\in E'$, have absolute value at least $cM^{-1/12}$. This gives $M^{-1/12+1/(3q)}=M^{b(s)}$ and
includes $q=\infty$. Away from $q=4$ there is no logarithm and $\max\{a(s),b(s)\}=\chi(s)$.

In the critical case $q=4$, equivalently $s=4/3$, we have $\chi(s)=0$ and $u=1/4$. We average in $x$.
The function $\mathfrak h_n$ in \cite{Markett1984} is our $h_n$. By \cite[Lemma~1, (2.6)]{Markett1984}
the norm $\|h_n\|_{L_4(\R)}$ is comparable to $n^{-1/8}(\log n)^{1/4}$ as $n\to\infty$. Thus there are
absolute constants $c_1>0$ and $n_1\ge2$ such that
\[
 \int_{\R}|h_n(x)|^4\,dx\ge c_1n^{-1/2}\log n,\qquad n\ge n_1 .
\]
By \cite[(2.3)]{Markett1984} there are absolute constants $C_1,\gamma_0>0$ such that $|h_n(x)|\le
C_1e^{-\gamma_0 x^2}$ for $x^2>2(2n+1)$. Put $$
X=\sqrt{2(6M+1)}.
$$ If $n\le3M$ and $|x|>X$, then $x^2>2(2n+1)$ and $e^{-4\gamma_0 x^2}\le e^{-2\gamma_0 X^2}e^{-2\gamma_0 x^2}$, so
\[
 \int_{|x|>X}|h_n(x)|^4\,dx\le C_1^4e^{-2\gamma_0 X^2}\int_{\R}e^{-2\gamma_0 x^2}\,dx
 \le C_2e^{-24\gamma_0 M},\qquad C_2=C_1^4\sqrt{\pi/(2\gamma_0)} .
\]
Choose $M\ge n_1$ so large that $C_2e^{-24\gamma_0 M}\le\frac{c_1}2(3M)^{-1/2}\log M$. For $n\in E$ we
have $n_1\le M\le n\le3M$, whence $n^{-1/2}\log n\ge(3M)^{-1/2}\log M$. Subtracting the contribution of
$|x|>X$ gives $\int_{-X}^{X}|h_n|^4\ge\frac{c_1}2(3M)^{-1/2}\log M$. The sum over $E$ is finite and
$|E|\ge M$, hence
\[
 \int_{-X}^{X}\sum_{n\in E}|h_n(x)|^4\,dx
 \ge|E|\,\frac{c_1}2(3M)^{-1/2}\log M
 \ge\frac{c_1}{2\sqrt3}\,M^{1/2}\log M .
\]
The interval $[-X,X]$ has length $2\sqrt{12M+2}\le8\sqrt M$, and the average of a continuous function
on it is at most its maximum. Thus
\[
 \sup_x\sum_{n\in E}|h_n(x)|^4\ge\frac{c_1}{16\sqrt3}\,\log M ,
\]
Taking fourth roots proves the assertion for $q=4$.
\end{proof}

\begin{lemma}[sharp block estimate]\label{lem:herder-shell-law}
Let \(1\le q\le\infty\) and \(s=q/(q-1)\) (thus \(s=\infty\) for \(q=1\) and \(s=1\) for \(q=\infty\)).
As in Section~\ref{prelim}, put \(u=\frac14\mathbf 1_{\{s=4/3\}}\). For all sufficiently large integers
\(M\),
\begin{equation}
\label{eq:herder-shell-law}
 \sup_{x\in\mathbb R}\Bigl(\sum_{M\le k<2M}|h_k(x)|^q\Bigr)^{1/q}
 \asymp_q M^{\chi(s)}(\log M)^{u},
\end{equation}
where for \(q=\infty\) the left-hand side is \(\sup_x\max_{M\le k<2M}|h_k(x)|\).
\end{lemma}

\begin{proof}
The upper bound for all $1\le q\le\infty$ follows from \cite[Lemma~4.3]{HerMinCompanion}, where $\bar a(s)=\chi(s)$ and $L_s(M)\asymp(\log M)^u$ for $M\ge2$. The lower bound follows from
Lemma~\ref{lem:dense-shell} with $E=\{M,\ldots,2M-1\}$.
\end{proof}

The block estimate in \cite{HerMinCompanion} is unweighted. We need the weight \(k^\gamma\) for
arbitrary real \(\gamma\). Summing over blocks in Lemma~\ref{lem:herder-shell-law} gives the following
result.

\begin{lemma}[weighted kernel]\label{lem:herder-weighted-kernel}
Let \(1\le s\le\infty\), \(q=s/(s-1)\), \(\gamma\in\mathbb R\), \(N\ge1\) and
\begin{equation}
\label{eq:herder-weighted-kernel}
 K_N(\gamma,q)=\sup_{x\in\mathbb R}
 \Bigl(\sum_{k=1}^{N}k^{\gamma q}|h_k(x)|^q\Bigr)^{1/q}
 \ \ (1\le q<\infty),
 \qquad
 K_N(\gamma,\infty)=\max_{1\le k\le N}k^{\gamma}\|h_k\|_\infty .
\end{equation}
Suppose \(\gamma+\chi(s)>0\). Then, with constants depending only on \(s\) and \(\gamma\),
\begin{equation}
\label{eq:herder-weighted-kernel-law}
 K_N(\gamma,q)\asymp N^{\gamma+\chi(s)}\bigl(\log(2+N)\bigr)^{u}.
\end{equation}
\end{lemma}

\begin{proof}
On the dyadic block $M\le k<2M$ we have $k^\gamma\asymp M^\gamma$ for either sign of $\gamma$. By
Lemma~\ref{lem:herder-shell-law} the norm $\sup_x\bigl(\sum_{M\le k<2M}k^{\gamma
q}|h_k(x)|^q\bigr)^{1/q}$ of the part of \eqref{eq:herder-weighted-kernel} indexed by this block is at
most $CM^{\gamma+\chi(s)}(\log(2+M))^u$. For $q<\infty$ we sum the $q$th powers of these bounds, and
for $q=\infty$ we take their maximum. This proves the upper bound since $\gamma+\chi(s)>0$. For large
$N$ the same lemma on the block starting at $M=\lfloor N/2\rfloor$ gives the lower bound, since
$k^\gamma\asymp N^\gamma$ there and $\log M\ge\frac14\log(2+N)$ for $N\ge9$. By
\eqref{eq:herder-turning-cap} the finitely many initial blocks can be absorbed into the constant. For
small $N$ the lower bound follows from $K_N(\gamma,q)\ge\|h_1\|_\infty>0$.
\end{proof}

\section{Sharp bounds for the noise kernel}\label{sec:herder-noise-kernel}

Let \(1\le p\le\infty\). For \(N\ge r\) put
\begin{equation}
\label{eq:herder-noise-kernel-def}
 K_{N,r,p}:=
 \sup_{x\in\mathbb R}
 \left(\sum_{k=r}^{N}|P_k^{(r)}(x)|^{p/(p-1)} w(x)^{p/(2(p-1))}\right)^{(p-1)/p}.
\end{equation}
For $p=1$ the expression in parentheses is interpreted as $\max_{r\le k\le N}\lvert P_k^{(r)}(x)\rvert\sqrt{w(x)}$.

\begin{theorem}[noise kernel for the derivative]\label{thm:herder-noise-kernel}
For fixed \(r\ge1\) and \(p\) and all sufficiently large \(N\),
\begin{equation}
\label{eq:herder-noise-kernel-law}
 K_{N,r,p}\asymp_{r,p} N^{R+\chi(p)}(\log N)^{v}.
\end{equation}
\end{theorem}

\begin{proof}
With $n=k-r$, identities \eqref{eq:herder-derivative-identity} and \eqref{eq:herder-factorial-comparison} give
\[
2^{r/2}K_{N-r}(R,p/(p-1))\le K_{N,r,p}\le C_r\{1+K_{N-r}(R,p/(p-1))\}.
\]
Lemma~\ref{lem:herder-weighted-kernel} applies since $R+\chi(p)\ge5/12>0$. For $N\ge2r$ we have
$N-r\asymp N$. The lemma gives the required order, including the endpoint $p=1$ ($p/(p-1)=\infty$) and
the logarithm at $p=4/3$.
\end{proof}

In \eqref{eq:herder-noise-kernel-def} we take the $\ell_{p/(p-1)}$ norm at fixed $x$ before taking the
supremum. This captures the joint behavior of Hermite functions. For $p>1$, replacing each function by
its own maximum before summing may yield a weaker bound (see \cite[Remark~4.8]{HerMinCompanion}).
Differentiation introduces the factor $a_{k,r}$ from \eqref{eq:herder-derivative-identity} and
preserves the order of operations.

\section{Sharp bounds for the series remainder}\label{sec:herder-tail-law}

The remainder norm depends on the joint behavior of all indices above $N$. We first define the
corresponding kernel. Let \(1\le s\le\infty\) and
\begin{equation}
\label{eq:herder-tail-kernel-def}
 B_{N,r,s}:=\sup_{x\in\mathbb R}
 \left(\sum_{k>N}\langle k\rangle^{-\mu s/(s-1)}
 |P_k^{(r)}(x)|^{s/(s-1)} w(x)^{s/(2(s-1))}\right)^{(s-1)/s}.
\end{equation}
For $s=1$ the expression in parentheses means $\sup_{k>N}\langle k\rangle^{-\mu}\lvert
P_k^{(r)}(x)\rvert\sqrt{w(x)}$. Recall that $\beta=\lambda-\chi(s)>0$.

\begin{theorem}[remainder of the differentiated series]\label{thm:herder-tail-law}
Let \(r\ge1\) and \(\mu>\chi(s)+r/2\). For all sufficiently large \(N\),
\begin{equation}
\label{eq:herder-tail-law}
 B_{N,r,s}\asymp N^{-\beta}(\log N)^{u}.
\end{equation}
Every \(f\in W_s^\mu\) has a representative that is \(r\) times continuously differentiable, and the series
\begin{equation}\label{eq:herder-derivative-series}
 f^{(r)}(x)\sqrt{w(x)}=\sum_{k\ge r} f_k P_k^{(r)}(x)\sqrt{w(x)}
\end{equation}
converges uniformly on \(\mathbb R\). For every \(N\ge0\),
\begin{equation}
\label{eq:herder-tail-error-identity}
 \sup_{f\in W_s^\mu}
 \bigl\|(f-S_N f)^{(r)}\sqrt w\bigr\|_\infty
 =B_{N,r,s}.
\end{equation}
\end{theorem}

\emph{Proof idea.} By \eqref{eq:herder-derivative-identity}, with $n=k-r$ the terms $\langle
k\rangle^{-\mu}P_k^{(r)}\sqrt w$ are comparable in absolute value to $\langle n\rangle^{-\lambda}h_n$.
We thus need estimates for Hermite functions with weight $\langle n\rangle^{-\lambda}$. Summing the
dyadic block bounds beyond the cutoff gives the upper bound in (\ref{eq:herder-tail-law}) with cutoff
$N$. A single block in Lemma~\ref{lem:dense-shell} gives the lower bound. Equality
(\ref{eq:herder-tail-error-identity}) follows by duality on finite portions of the series.

\begin{proof}
\emph{Reduction to Hermite functions.} By Lemma~\ref{lem:herder-derivative-identity}, setting \(n=k-r\) gives
\begin{equation}
\label{eq:herder-tail-reduction}
 \langle k\rangle^{-\mu}P_k^{(r)}(x)\sqrt{w(x)}
 =\langle k\rangle^{-\mu}a_{k,r}h_n(x),
 \qquad
 c\langle n\rangle^{-\lambda}\le\langle k\rangle^{-\mu}a_{k,r}\le C\langle n\rangle^{-\lambda},
\end{equation}
since \(\langle k\rangle\asymp_r\langle n\rangle\) and \(a_{k,r}\asymp_r\langle n\rangle^{R}\) by
\eqref{eq:herder-factorial-comparison}. The factor \(\langle k\rangle^{-\mu}a_{k,r}\) is positive and
the shift \(N\mapsto N-r\) changes only the constants.

\emph{Upper bound.} Partition \(n>N-r\) into dyadic blocks \([M,2M)\) starting at \(M=N-r+1\asymp N\).
On \(M\le n<2M\) the weight \(\langle n\rangle^{-\lambda}\) is comparable to \(M^{-\lambda}\) for
either sign of \(\lambda\). By \eqref{eq:herder-tail-reduction} and Lemma~\ref{lem:herder-shell-law}
with exponent \(s/(s-1)\), the contribution of this block to \(B_{N,r,s}\) has order
\(M^{\chi(s)-\lambda}(\log M)^{u}=M^{-\beta}(\log M)^u\). Since \(\beta>0\), the sum over
\(M=2^j(N-r+1)\), \(j\ge0\), is controlled by the first block and gives \(N^{-\beta}(\log N)^u\),
including \(s=1\) and \(s=\infty\).

\emph{Lower bound.} Put \(q=s/(s-1)\) and choose \(M_0\) so that Lemma~\ref{lem:dense-shell} applies
for \(M\ge M_0\). Take \(N\) large enough that \(M=N-r+1\ge M_0\). The block \(E=\{M,\ldots,2M-1\}\)
lies in \([M,3M]\) and contains \(M\) indices. On this block \(\langle n\rangle^{-\lambda}\ge
cM^{-\lambda}\) and the indices \(k=n+r\), \(n\in E\), exceed \(N\). By
\eqref{eq:herder-tail-reduction} and Lemma~\ref{lem:dense-shell},
\[
 B_{N,r,s}\ge cM^{-\lambda}\sup_x\Bigl(\sum_{n\in E}|h_n(x)|^q\Bigr)^{1/q}
 \ge cM^{-\beta}(\log M)^u .
\]
Since \(M\asymp N\), this proves the lower bound in \eqref{eq:herder-tail-law}, including \(s=1\),
\(s=4/3\) and \(s=\infty\).

\emph{Convergence of the differentiated series.} Let \(f\in W_s^\mu\) and put \(\varphi_k=\langle
k\rangle^\mu f_k\), so that \(\|(\varphi_k)\|_{\ell_s}\le1\). For \(K<L\), H\"older's inequality with
exponents \(s\) and \(s/(s-1)\) gives
\[
 \sup_{x\in\mathbb R} \Bigl|\sum_{K<k\le L}f_k P_k^{(r)}(x)\sqrt{w(x)}\Bigr|
 \le\|(\varphi_k)_{K<k\le L}\|_{\ell_s}B_{K,r,s}\le B_{K,r,s},
\]
and by \eqref{eq:herder-tail-law} we have \(B_{K,r,s}\to0\) as \(K\to\infty\). Hence \(\sum_k f_k
P_k^{(r)}\sqrt w\) converges uniformly on \(\mathbb R\). Write its sum as \(g\sqrt w\) with \(g\)
continuous. On \([-A,A]\) the weight \(w\) is bounded away from zero, so \((S_N f)^{(r)}\to g\)
uniformly there, while \(S_N f\to f\) in \(L_2[-A,A]\). Write \(S_N f=T_N+I^r(S_N f)^{(r)}\), where
\(T_N\) is the Taylor polynomial of \(S_N f\) of degree less than \(r\) at zero and \(I^r\) denotes
\(r\)-fold integration from zero. The second term converges to \(I^r g\) uniformly on \([-A,A]\). Thus
the polynomials \(T_N\) converge in \(L_2[-A,A]\), and hence uniformly, to a polynomial \(T\) of degree
less than \(r\). Consequently \(f=T+I^r g\) almost everywhere on \([-A,A]\). The function \(T+I^r g\)
is \(r\) times continuously differentiable and its \(r\)th derivative equals \(g\). Since \(A\) is
arbitrary, \(f^{(r)}\sqrt w=g\sqrt w=\sum_k f_k P_k^{(r)}\sqrt w\).

\emph{Identity (\ref{eq:herder-tail-error-identity}).} We have shown that \((f-S_N f)^{(r)}\sqrt
w=\sum_{k>N}\varphi_k\langle k\rangle^{-\mu}P_k^{(r)}\sqrt w\), so H\"older's inequality bounds the
left-hand side of \eqref{eq:herder-tail-error-identity} by \(B_{N,r,s}\). For the reverse bound fix
\(x\) and \(M>N\). By duality \eqref{eq:finite-duality} with \(t=s\) there exists a vector
\((\varphi_k)_{N<k\le M}\) with \(\|\varphi\|_{\ell_s}\le1\) such that the sum \(\sum_{N<k\le
M}\varphi_k\langle k\rangle^{-\mu}P_k^{(r)}(x)\sqrt{w(x)}\) equals the \(\ell_{s/(s-1)}\) norm of
\(\bigl(\langle k\rangle^{-\mu}P_k^{(r)}(x)\sqrt{w(x)}\bigr)_{N<k\le M}\). The polynomial
\(f=\sum_{N<k\le M}\langle k\rangle^{-\mu}\varphi_k P_k\) belongs to \(W_s^\mu\) and \(S_N f=0\). The
left-hand side of \eqref{eq:herder-tail-error-identity} is therefore at least this norm. Its supremum
over \(x\) and \(M\) equals \(B_{N,r,s}\).
\end{proof}

The entire derivative class is bounded in the weighted norm $\|\cdot\sqrt w\|_\infty$. Indeed,
$\mu>\chi(s)+R>0$ implies $|f_k|\le1$ for $f\in W_s^\mu$. For $N\ge r$, identities
\eqref{eq:herder-derivative-identity} and \eqref{eq:herder-tail-error-identity} give
\begin{equation}\label{eq:allmap-head-tail}
 U:=\sup_{f\in W_s^\mu}\|f^{(r)}\sqrt w\|_\infty
 \le\sum_{k=r}^{N}a_{k,r}\|h_{k-r}\|_\infty+B_{N,r,s}.
\end{equation}
Taking $N$ sufficiently large yields $U<\infty$.

\section{The best finite diagonal method}\label{sec:diagonal}

A real finite diagonal method is a rule of the form
\[
 A_\nu(y)=\sum_{k\in\Omega}\nu_k y_k{P_k}^{(r)},
 \qquad |\Omega|<\infty,\quad \nu_k\in\R.
\]
Its class has minimum error
\[
 \Ediag(\delta)=\inf_{\Omega,\ \nu}\ e_\delta(W_s^\mu,A_\nu,C_w(\mathbb R),\ell_p),
\]
where the infimum runs over all finite sets $\Omega\subset\N_0$ and all real families $\nu=(\nu_k)_{k\in\Omega}$.

\paragraph{Summation methods.}
For the upper bound we consider diagonal methods whose multipliers approach one at a prescribed rate.
Let $\nu=\{\nu_k^N\}$, $k=0,1,\ldots,N$, $N\in\N$, be a real triangular array. The associated
derivative recovery method is
\begin{equation}
\label{eq:stheta-method}
 S_N^\nu y=\sum_{k=0}^N\nu_k^N y_k P_k^{(r)} .
\end{equation}
Suppose that for some $C(\nu)>0$ and $\theta>0$,
\begin{equation}
\label{eq:stheta-qual}
 |1-\nu_k^N|\le C(\nu)\left(\frac kN\right)^\theta,
 \qquad 0^\theta=0,
 \qquad k=0,1,\ldots,N .
\end{equation}
Let $\mathcal S^\theta$ denote the class of methods \eqref{eq:stheta-method} satisfying
\eqref{eq:stheta-qual}. By \eqref{eq:stheta-qual} we have $|\nu_k^N|\le1+C(\nu)$, so the array is
uniformly bounded. Throughout, a method in $\mathcal S^\theta$ is fixed in advance. The notation
$C(\nu)=0$ means $\nu_k^N=1$ for all $k\le N$.

The method uses the initial segment $\Omega=\{0,1,\ldots,N\}$.

\paragraph{Examples.} The Fej\'er method $\nu_k^N=1-k/(N+1)$ satisfies
\eqref{eq:stheta-qual} with $\theta=1$, the Abel--Poisson method $\nu_k^N=e^{-k/N}$ with $\theta=1$,
the Gauss--Weierstrass method $\nu_k^N=e^{-k^2/N^2}$ with $\theta=2$, the Zygmund method
$\nu_k^N=1-(k/N)^\sigma$ with $\theta=\sigma$, and truncation $\nu_k^N=1$ with any $\theta>0$. The de
la Vall\'ee Poussin method, with $N=2n$, $\nu_k^{2n}=1$ for $k\le n$ and $\nu_k^{2n}=(2n-k)/n$ for
$n+1\le k\le2n$, satisfies \eqref{eq:stheta-qual} with any $\theta>0$ and $C(\nu)=2^\theta$.

\begin{theorem}[diagonal methods]\label{thm:diagonal}
Let $r\ge1$, $\mu>\chi(s)+r/2$, $1\le p,s\le\infty$ and $\beta>0$. Put
\begin{equation}
\label{eq:diag-N}
 t_\delta=\delta^{-1/(\alpha+\beta)}L_\delta^{(u-v)/(\alpha+\beta)} ,
\end{equation}
where, as before, $L_\delta=\log(\mathrm e/\delta)$.

{\rm(i)} Suppose the fixed method \eqref{eq:stheta-method} in $\mathcal S^\theta$ satisfies
$\theta>\beta$. There exist $N_1$ and $C$ depending only on $r,p,s,\mu,\theta,C(\nu)$ such that for all
$N\ge N_1$, every $\delta$, every $f\in W_s^\mu$ with $\mu>\chi(s)+r/2$ and every sequence $\xi$
satisfying $\|\xi\|_{\ell_p}\le\delta$, the data $y=(f_k+\xi_k)_{k\ge0}$ yield
\begin{equation}
\label{eq:stheta-accuracy}
 \bigl\|(f^{(r)}-S_N^\nu y)\sqrt w\bigr\|_\infty
 \le C\bigl\{N^{-\beta}(\log N)^u+\delta N^{\alpha}(\log N)^v\bigr\} .
\end{equation}

{\rm(ii)} If $\gamma_1t_\delta\le N\le\gamma_2t_\delta$ for some $0<\gamma_1\le\gamma_2$, then for all
sufficiently small $\delta>0$ the right-hand side of \eqref{eq:stheta-accuracy} has the order of the
right-hand side of \eqref{eq:diag-rate}, with constants also depending on $\gamma_1$ and $\gamma_2$. In
particular, with $N=\lceil t_\delta\rceil$ the method \eqref{eq:stheta-method} achieves this accuracy
on $W_s^\mu$ using at most $3t_\delta$ noisy coefficients.

{\rm(iii)} This order is sharp for the entire class. For all sufficiently small $\delta>0$,
\begin{equation}
\label{eq:diag-rate}
 \Ediag(\delta)\asymp
 \delta^{\beta/(\alpha+\beta)}
 L_\delta^{(\alpha u+\beta v)/(\alpha+\beta)} .
\end{equation}
\end{theorem}

\emph{Proof idea.} The error of $S_N^\nu$ splits into the series remainder, the bias from multipliers
$\nu_k^N\ne1$, and noise. We bound these terms by Theorem~\ref{thm:herder-tail-law}, the weighted
kernel (Lemma~\ref{lem:herder-weighted-kernel}), and Theorem~\ref{thm:herder-noise-kernel},
respectively. Choosing $N\asymp t_\delta$ balances the three bounds. For the lower bound, consider any
finite diagonal method on the block $[M+r,3M+r]$. Either at least $M$ multipliers are far from one,
producing large bias with zero noise, or at least $M$ are close to one, producing large noise error at
$f=0$. Lemma~\ref{lem:dense-shell} covers both cases, which yield the same order for $M\asymp
t_\delta$.

\begin{proof}
\emph{Balancing the terms.} Let $0<\gamma_1\le\gamma_2$ and $\gamma_1t_\delta\le N\le\gamma_2t_\delta$.
By \eqref{eq:log-L} and the definition of $t_\delta$, for sufficiently small $\delta$,
\begin{equation}
\label{eq:diag-balance}
 N^{-\beta}(\log N)^u
 \asymp\delta N^{\alpha}(\log N)^v
 \asymp\delta^{\beta/(\alpha+\beta)}
 L_\delta^{(\alpha u+\beta v)/(\alpha+\beta)} ,
\end{equation}
where the constants also depend on $\gamma_1$ and $\gamma_2$.

\emph{Part {\rm(i)}.} We follow the argument of \cite[Theorem~4.7]{HerMinCompanion}. By
Theorem~\ref{thm:herder-tail-law} the series $\sum_k f_k P_k^{(r)}\sqrt w$ converges uniformly to
$f^{(r)}\sqrt w$, so for any method $S_N^\nu$ in $\mathcal S^\theta$
\[
 f^{(r)}-S_N^\nu y
 =(f-S_N f)^{(r)}
 +\sum_{k=0}^N(1-\nu_k^N)f_k P_k^{(r)}
 -\sum_{k=0}^N\nu_k^N\xi_k P_k^{(r)} ,
\]
and the terms with $k<r$ vanish.

\emph{Remainder.} By Theorem~\ref{thm:herder-tail-law} and \eqref{eq:herder-tail-error-identity} the
first term multiplied by $\sqrt w$ is bounded in absolute value by $B_{N,r,s}\le CN^{-\beta}(\log
N)^u$.

\emph{Noise.} H\"older's inequality with exponents $p$ and $p/(p-1)$, definition
\eqref{eq:herder-noise-kernel-def} and the bound $|\nu_k^N|\le1+C(\nu)$ give the estimate
$(1+C(\nu))\delta K_{N,r,p}$ for the weighted third term. Theorem~\ref{thm:herder-noise-kernel} bounds
this by $C\delta N^{\alpha}(\log N)^v$.

\emph{Bias.} Put $\varphi_k=\langle k\rangle^\mu f_k$, $\omega=\theta-\lambda$ and $n=k-r$. By
\eqref{eq:herder-derivative-identity}, \eqref{eq:herder-factorial-comparison}, condition
\eqref{eq:stheta-qual} and H\"older's inequality, the second term satisfies
\[
\sup_x\sum_{k=r}^N|1-\nu_k^N||f_k||P_k^{(r)}(x)|\sqrt w
\le CN^{-\theta}\{1+K_N(\omega,s/(s-1))\}.
\]
By Lemma~\ref{lem:herder-weighted-kernel}, since $\omega+\chi(s)=\theta-\beta>0$, this is at most
$CN^{-\beta}(\log N)^u$. Adding the bounds yields \eqref{eq:stheta-accuracy}.

\emph{Part {\rm(ii)}.} The first assertion follows from \eqref{eq:diag-balance}. For small $\delta$ the
balancing condition implies $N\ge N_1$. With $N=\lceil t_\delta\rceil$ and small $\delta$ we have
$t_\delta>1$ and $t_\delta\le N\le2t_\delta$, so the balance applies with $\gamma_1=1$ and
$\gamma_2=2$. The method uses at most $N+1\le3t_\delta$ coefficients.

\emph{Part {\rm(iii)}.} The upper bound in \eqref{eq:diag-rate} follows from {\rm(i)}--{\rm(ii)}. For
the lower bound extend an arbitrary finite sequence $\nu$ by zeros and on the index interval
$[M+r,3M+r]$ put
\[
 \mathcal A=\{k:|1-\nu_k|\ge1/2\},\qquad
 \mathcal K=\{k:|1-\nu_k|<1/2\}.
\]
One of the sets $\mathcal A,\mathcal K$ has at least $M$ indices, so Lemma~\ref{lem:dense-shell}
applies after shifting the indices. On $\mathcal K$ we have $|\nu_k|>1/2$. If $|\mathcal A|\ge M$,
duality \eqref{eq:finite-duality} with $t=s$ on $\mathcal A$, Lemma~\ref{lem:dense-shell} with
$q=s/(s-1)$ and identity \eqref{eq:herder-derivative-identity} give the bias lower bound
$cM^{-\beta}(\log M)^u$ for $\xi=0$. If $|\mathcal K|\ge M$, the same duality with $t=p$ for noise
$\xi$ supported on $\mathcal K$ (scaled by $\delta$), Lemma~\ref{lem:dense-shell} with $q=p/(p-1)$ and
the same identity give the noise lower bound $c\delta M^\alpha(\log M)^v$ for $f=0$. Thus any finite
diagonal method has error at least $c\min\{M^{-\beta}(\log M)^u,\ \delta M^\alpha(\log M)^v\}$. Choose
an integer $M$ with $t_\delta\le M\le2t_\delta$. By \eqref{eq:diag-balance} both terms in the minimum
have the order of the right-hand side of \eqref{eq:diag-rate}.
\end{proof}
\section{Minimax error over all methods}\label{sec:all-map}

We now find the sharp order of the error over all recovery methods. Comparison with
Section~\ref{sec:diagonal} will identify when diagonal methods are order-optimal in this larger class.

First we reduce the minimax error $\Eall(\delta)$ to a method-independent quantity, the modulus of
indistinguishability (Lemma~\ref{lem:allmap-reduction}). We derive upper bounds
(Lemma~\ref{lem:allmap-upper}, proved in Appendix~\ref{app:allmap-upper}) and matching lower bounds
(Lemma~\ref{lem:allmap-lower-blocks}) for this modulus. Section~\ref{sec:explicit-method} constructs an
explicit linear method attaining this order.

Suppose $f\in W_s^\mu$ and the coefficients of $f$ satisfy $\|(f_k)\|_{\ell_p}\le\delta$. The zero data
$y=0$ can arise from $f$ with noise $\xi=-(f_k)$ or from $-f$ with noise $\xi=(f_k)$. Both
perturbations are admissible. No method can distinguish $f$ from $-f$, so its error on at least one of
them is at least $\|f^{(r)}\sqrt w\|_\infty$. The supremum of these quantities,
\begin{equation}\label{eq:allmap-modulus}
 D_r(\delta)=\sup\left\{
 \|f^{(r)}\sqrt w\|_\infty:
 f\in W_s^\mu,\ \|(f_k)\|_{\ell_p}\le\delta
 \right\}
\end{equation}
is called the \emph{modulus of indistinguishability}. Its finite-information counterpart
$D_\Omega(\delta)$ is defined in \eqref{eq:allmap-modulus-omega}.

For the phase diagram and the next section we need the two branches $a$ and $b$ given by the functions
$a(t)$ and $b(t)$ in Section~\ref{prelim}. The exponent $a(t)$ arises in the oscillatory region of the
Hermite functions and $b(t)$ near the turning point (proof of Lemma~\ref{lem:dense-shell}). For
$j\in\{a,b\}$ put
\[
 \gamma_j=\lambda-j(s),\qquad \eta_j=R+j(p),\qquad
 \rho_j=\gamma_j+\eta_j,\qquad e_j=\frac{\gamma_j}{\rho_j},
 \qquad e_*=\min\{e_a,e_b\},
\]
\[
 \Lambda=\lambda a(p)+R a(s).
\]
Here $\gamma_j$ describes power decay of the smoothness contribution and $\eta_j$ power growth of the
noise contribution as the block indices increase. Balancing these powers gives $e_j$ (see the paragraph
on balancing exponents below). By Lemma~\ref{lem:allmap-reduction} the minimax error $\Eall(\delta)$
and the modulus $D_r(\delta)$ differ by at most a factor of two. Thus it suffices to bound
$D_r(\delta)$ from above and construct functions giving matching lower bounds.

\begin{figure}[ht]
\centering
\includegraphics[width=0.9\textwidth]{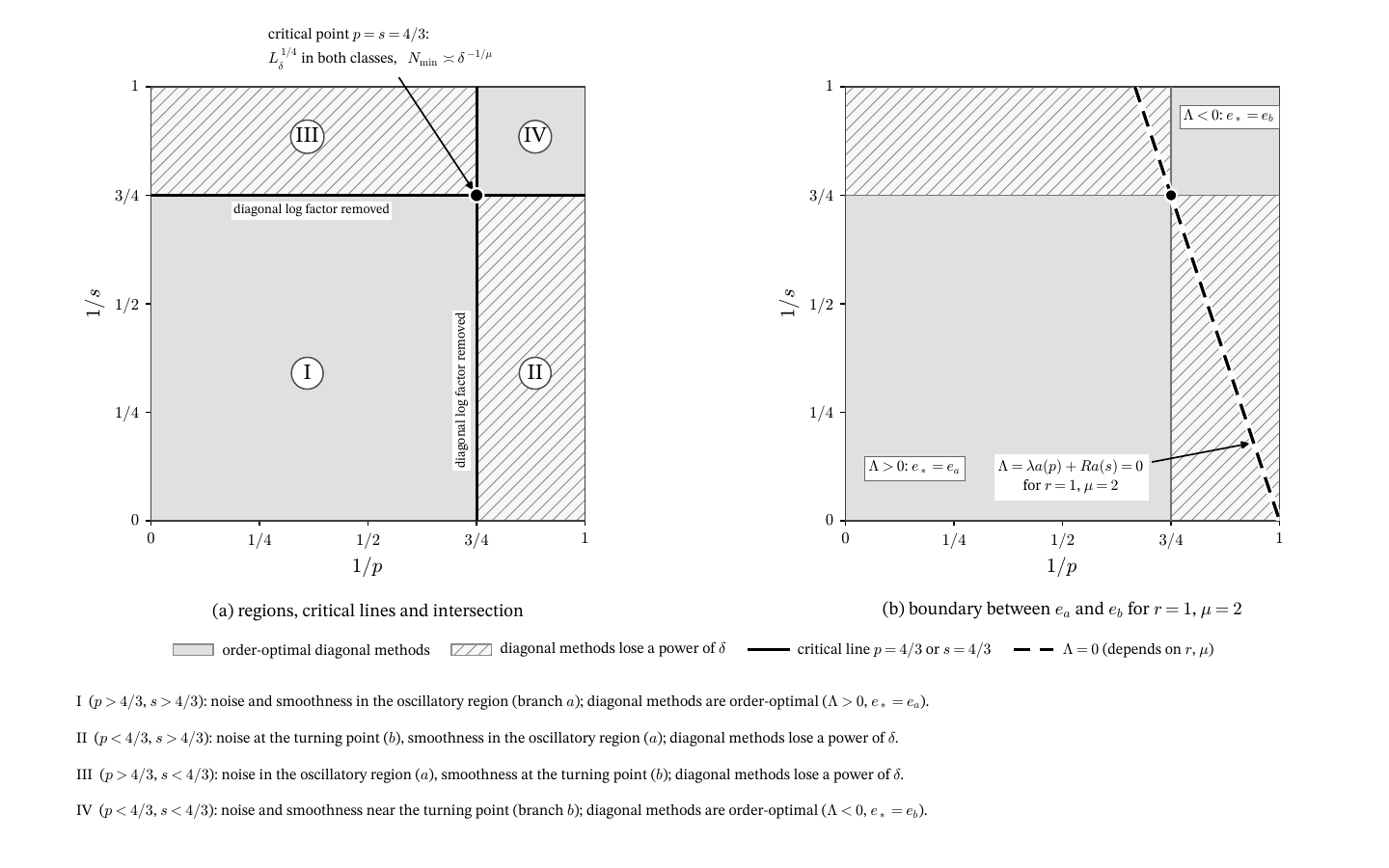}
\caption{Phase diagram in the square $(1/p,1/s)\in[0,1]^2$. The lines $1/p=3/4$ and
$1/s=3/4$ correspond to $p=4/3$ and $s=4/3$, where $a(t)=b(t)=0$. To the left or below the respective
line ($t>4/3$), the exponent $\chi(t)$ in the noise kernel ($t=p$) or the remainder ($t=s$) is
determined by the oscillatory region, $\chi(t)=a(t)$. To the right or above ($t<4/3$), the turning
point region gives $\chi(t)=b(t)$. In regions~I and~IV the exponents $p,s$ lie strictly on the same
side of $4/3$. Regions~II and~III are mixed. In panel~(b) the dashed line $\Lambda=0$ separating $e_a$
and $e_b$ is drawn for $r=1$ and $\mu=2$. Its position depends on $r$ and $\mu$, whereas the regions
and critical lines are independent of these parameters. We assume $\beta=\lambda-\chi(s)>0$
throughout.}\label{fig:phase}
\end{figure}

\paragraph{Regions of the phase diagram.}
The \emph{critical lines} $p=4/3$ and $s=4/3$ divide the square $(1/p,1/s)\in[0,1]^2$ into four regions
(Figure~\ref{fig:phase}). In regions~I ($p,s>4/3$) and IV ($p,s<4/3$), $p$ and $s$ lie strictly on the
same side of $4/3$. In regions~II ($p<4/3<s$) and III ($s<4/3<p$) they lie strictly on opposite sides.
We call regions~II and~III without their boundaries the \emph{open mixed regions}. The intersection
$p=s=4/3$ is the \emph{doubly critical point} (or double point). Points where only one of $p,s$ equals
$4/3$ lie on a \emph{single critical line}. Branch $a$ governs the oscillatory region and branch $b$
the turning point region. For $t>4/3$ the larger exponent is $a(t)$, while for $t<4/3$ it is $b(t)$.
Thus in each region one branch dominates for noise ($t=p$) and one for smoothness ($t=s$), as indicated
in Figure~\ref{fig:phase}.

\begin{theorem}[full minimax phase diagram]\label{thm:all-map}
Let $r\ge1$, $\mu > \chi(s) + r/2$, $1\le p,s\le\infty$ and $\beta>0$.

(i) As $\delta\downarrow0$,
\[
 \Eall(\delta)\asymp\delta^{e_*},
 \qquad e_*=\min\{e_a,e_b\},
\]
except at the double point $p=s=4/3$, where
\[
 \Eall(\delta)\asymp
 \delta^{\lambda/\mu}L_\delta^{1/4}.
\]
For $\Lambda>0$ we obtain the oscillatory branch $e_*=e_a$, for $\Lambda<0$ the turning point branch
$e_*=e_b$, and for $\Lambda=0$ the exponents coincide. No logarithmic factor occurs on a single
critical line. The explicit linear method $A_{N_\delta,\delta}$ attains this order
(Proposition~\ref{prop:explicit-method}).

(ii) We always have $\beta/(\alpha+\beta)\le e_*$, with equality when $p,s$ lie strictly on the same
side of $4/3$ or at least one equals $4/3$. The inequality is strict in the open mixed regions. Thus
diagonal methods (Theorem~\ref{thm:diagonal}) are order-optimal in regions~I and~IV and at the double
point. In the open mixed regions $\Ediag(\delta)\ge c\delta^{-\varepsilon}\Eall(\delta)$ for some
$\varepsilon>0$. On a single critical line the powers of $\delta$ agree, but $\Ediag$ contains a
positive power of $L_\delta$.
\end{theorem}

We prove Theorem~\ref{thm:all-map} after Lemma~\ref{lem:allmap-reduction}.

Figure~\ref{fig:phase} shows the phase diagram in the $(1/p,1/s)$ plane. The lines $1/p=3/4$ and
$1/s=3/4$ divide the square into four regions. Each region indicates which zone determines the order of
noise amplification (exponent $p$) and of the series remainder (exponent $s$), and whether diagonal
methods attain the minimax order. Table~\ref{tab:phase} gives the sharp orders of all three quantities.

\begin{table}[ht]
\centering
\caption{Sharp orders in the phase diagram for $\beta=\lambda-\chi(s)>0$ and
$\delta\downarrow0$, with $K$ fixed and sufficiently large. The columns for diagonal methods, all
methods and the minimum number of coefficients refer to Theorem~\ref{thm:diagonal},
Theorem~\ref{thm:all-map} and, for $N_{\min}$, Theorem~\ref{thm:finite-info},
respectively.}\label{tab:phase} \small
\renewcommand{\arraystretch}{1.4}
\begin{tabular}{|p{6cm}|p{2.8cm}|p{1.5cm}|p{2.2cm}|}
\hline
Region, $\beta$, $\alpha$ & Diagonal methods & All methods & $N_{\min}^{(r)}(\delta;K)$ \\
\hline
I{:} $p>4/3$, $s>4/3$;
$\beta=\lambda-a(s)$, $\alpha=R+a(p)$ &
$\delta^{\,e_a}$ & $\delta^{\,e_a}$ ($e_*=e_a$) &
$\delta^{-1/\rho_a}$ \\
\hline
IV{:} $p<4/3$, $s<4/3$;
$\beta=\lambda-b(s)$, $\alpha=R+b(p)$ &
$\delta^{\,e_b}$ & $\delta^{\,e_b}$ ($e_*=e_b$) &
$\delta^{-1/\rho_b}$ \\
\hline
II{:} $p<4/3$, $s>4/3$, $\beta=\lambda-a(s)$, $\alpha=R+b(p)$ & $\delta^{\beta/(\alpha+\beta)}$,
exponent below $e_*$ & $\delta^{\,e_*}$ & $\delta^{-e_*/\beta}$ \\
\hline
III{:} $p>4/3$, $s<4/3$, $\beta=\lambda-b(s)$, $\alpha=R+a(p)$ & $\delta^{\beta/(\alpha+\beta)}$,
exponent below $e_*$ & $\delta^{\,e_*}$ & $\delta^{-e_*/\beta}$ \\
\hline
Line $s=4/3$, $p\ne4/3$, $\beta=\lambda$, $\alpha=R+\chi(p)$ &
$\delta^{\beta/(\alpha+\beta)}\allowbreak L_\delta^{\alpha/(4(\alpha+\beta))}$ &
$\delta^{\beta/(\alpha+\beta)}$ & $\delta^{-1/(\alpha+\beta)}\allowbreak L_\delta^{1/(4\beta)}$ \\
\hline
Line $p=4/3$, $s\ne4/3$, $\beta=\lambda-\chi(s)$, $\alpha=R$ &
$\delta^{\beta/(\alpha+\beta)}\allowbreak L_\delta^{\beta/(4(\alpha+\beta))}$ &
$\delta^{\beta/(\alpha+\beta)}$ & $\delta^{-1/(\alpha+\beta)}$ \\
\hline
Double point $p=s=4/3$, $\beta=\lambda$, $\alpha=R$ & $\delta^{\lambda/\mu}L_\delta^{1/4}$ &
$\delta^{\lambda/\mu}L_\delta^{1/4}$ & $\delta^{-1/\mu}$ \\
\hline
\end{tabular}
\end{table}

\paragraph{Balancing the exponents.}\label{par:allmap-exponents}
Put $$
\Delta=1/s-1/p=a(p)-a(s), \qquad M_j=\delta^{-1/\rho_j}, \quad
j\in\{a,b\}, \quad0<\delta<1 .
$$

The following identities guide the partition of indices. They determine the balancing indices $M_a$ and
$M_b$ for the two branches and the sign of $e_a-e_b$. Direct calculation with $b=a/3$ gives
\begin{equation}\label{eq:allmap-exponent-identities}
 \rho_a=\mu+\Delta,\qquad \rho_b=\mu+\frac\Delta3,\qquad
 \gamma_b\eta_a-\gamma_a\eta_b=\frac23\Lambda ,
\end{equation}
\begin{equation}\label{eq:allmap-balance-j}
 \delta M_j^{\eta_j}=M_j^{-\gamma_j}=\delta^{e_j},\qquad j\in\{a,b\},
\end{equation}
The second identity follows from $e_j=1-\eta_j/\rho_j$. By definition $\chi(s)=\max\{a(s),b(s)\}$,
hence $\gamma_a,\gamma_b\ge\lambda-\chi(s)>0$. Since $R\ge1/2$, we have $\eta_a\ge1/4$ and
$\eta_b\ge5/12$, so $0<e_a,e_b<1$. The third identity in \eqref{eq:allmap-exponent-identities} gives
$e_a-e_b=-2\Lambda/(3\rho_a\rho_b)$. Thus $e_b-e_a$ has the sign of $\Lambda$.

On a block of order $M_a$ the noise and smoothness powers balance in the oscillatory region, and on a
block of order $M_b$ they balance near the turning point. Their respective values are $\delta^{e_a}$
and $\delta^{e_b}$. In the proof of Lemma~\ref{lem:allmap-upper} (Appendix~\ref{app:allmap-upper})
these indices separate three ways of assigning coefficients to the noise and smoothness constraints.

For any set of shifted indices $E\subset\N_0$ put
\[
 \Phi_x(E)=\bigl\|(\langle n\rangle^R|h_n(x)|)_{n\in E}\bigr\|_{\ell_{p/(p-1)}},
 \qquad
 \Psi_x(E)=\bigl\|(\langle n\rangle^{-\lambda}|h_n(x)|)_{n\in E}\bigr\|_{\ell_{s/(s-1)}},
\]
with value zero for empty $E$. For infinite $E$ we allow the value $+\infty$.

\begin{lemma}[upper bound for the modulus of indistinguishability]\label{lem:allmap-upper}
Suppose $r\ge1$, $\mu>\chi(s)+r/2$, $(p,s)\ne(4/3,4/3)$ and the numbers $p,s$ do not lie strictly on
the same side of $4/3$. Then
\[
 D_r(\delta)\le C\delta^{e_*},\qquad 0<\delta<1 .
\]
\end{lemma}

Lemma~\ref{lem:allmap-upper} is proved in Appendix~\ref{app:allmap-upper}.

\paragraph{Lower bounds.}
Put
\[
 d_k(x)=\bigl|P_k^{(r)}(x)\bigr|\sqrt{w(x)},\qquad k\ge r .
\]

Let $J$ be a finite set of integers $k\ge r$ in $[M,3M]$ (we choose a subset $J$ below). Fix
$x_0\in\R$, let $\sigma_k$ be the sign of $P_k^{(r)}(x_0)$, and take $\varphi_k\ge0$ for $k\in J$. The
polynomial $f=\sum_{k\in J}\sigma_k \varphi_k P_k$ satisfies
\[
 f^{(r)}(x_0)\sqrt{w(x_0)}=\sum_{k\in J}\varphi_k d_k(x_0),\qquad
 \|(f_k)\|_{\ell_p}=\|\varphi\|_{\ell_p},\qquad
 \|(\langle k\rangle^\mu f_k)\|_{\ell_s}\le(3M+1)^\mu\|\varphi\|_{\ell_s}.
\]
Since $D_r(\delta)\ge\|f^{(r)}\sqrt w\|_\infty\ge f^{(r)}(x_0)\sqrt{w(x_0)}$ for every admissible $f$, we have
\begin{equation}\label{eq:allmap-witness}
 D_r(\delta)\ge\sum_{k\in J}\varphi_k d_k(x_0), \qquad\text{if}\quad
\|\varphi\|_{\ell_p}\le\delta,\quad \|\varphi\|_{\ell_s}\le(3M+1)^{-\mu}.
\end{equation}

\begin{lemma}[block lower bounds]\label{lem:allmap-lower-blocks}
Let $r\ge1$ and $\mu>\chi(s)+r/2$. There exist $c>0$ and $M_0$ such that for every integer $M\ge M_0$
and every $\delta>0$,
\begin{equation}
\label{eq:allmap-lower-block}
 D_r(\delta)\ge c\min\left\{M^{-\gamma_a},\ \delta M^{\eta_a}\right\},
 \qquad
 D_r(\delta)\ge c\min\left\{M^{-\gamma_b},\ \delta M^{\eta_b}\right\}.
\end{equation}
If in addition $p=s=4/3$, then for all sufficiently small $\delta>0$,
\begin{equation}
\label{eq:allmap-lower-critical}
 D_r(\delta)\ge c\,\delta^{\lambda/\mu}L_\delta^{1/4}.
\end{equation}
\end{lemma}

\emph{Proof idea.} A polynomial with suitably signed coefficients on a finite set $J$ of indices in
$[M,3M]$ is admissible for $D_r(\delta)$ if the coefficients are small in both $\ell_p$ and the
weighted $\ell_s$ norm, as in \eqref{eq:allmap-witness}. We take equal magnitudes as large as permitted
on a set $J$ where all $d_k$ are large at one point. At $x=0$ at least $cM$ indices satisfy $d_k\ge
cM^{R-1/4}$, and near a turning point at least $cM^{1/3}$ indices satisfy $d_k\ge cM^{R-1/12}$. In both
cases the lower bound is the minimum of the noise-limited contribution $\delta M^{\eta_j}$ and the
smoothness-limited contribution $M^{-\gamma_j}$, giving \eqref{eq:allmap-lower-block}. At the doubly
critical point $p=s=4/3$ we choose magnitudes proportional to $d_k^3$ and use
Lemma~\ref{lem:dense-shell} for the sum of fourth powers.

\begin{proof}
All three lower bounds follow from \eqref{eq:allmap-witness} by choosing $(J,x_0)$ and $\varphi_k$ appropriately.

\emph{General bound for equal coefficient magnitudes.} Let $J$ be a finite set of integers $k\ge r$ in
$[M,3M]$. Suppose $x_0\in\R$ and $d_k(x_0)\ge\zeta$ for $k\in J$. The numbers $\varphi_k=A$ with
$A=\min\{\delta|J|^{-1/p},(3M+1)^{-\mu}|J|^{-1/s}\}$ satisfy \eqref{eq:allmap-witness}, so
\[
 D_r(\delta)\ge A|J|\zeta
 =\min\bigl\{\delta|J|^{1-1/p},(3M+1)^{-\mu}|J|^{1-1/s}\bigr\}\zeta,
\]
The right-hand side is nondecreasing in $|J|$ since $1-1/p\ge0$ and $1-1/s\ge0$. If for some $\omega,
\vartheta>0$ we have $|J|\ge\kappa_1M^{\omega}$ and $\zeta\ge c_2M^{R-\vartheta}$ with constants
$\kappa_1,c_2>0$, then
\[
 D_r(\delta)\ge c\min\bigl\{\delta M^{R-\vartheta+\omega(1-1/p)},
 M^{R-\vartheta-\mu+\omega(1-1/s)}\bigr\}.
\]
Here $\omega$ describes the number of indices in $J$, and $\vartheta$ the decay of $|h_{k-r}(x_0)|$ on
$J$, since $d_k(x_0)=a_{k,r}|h_{k-r}(x_0)|$ and $a_{k,r}\asymp M^R$. The values of $\omega$ and
$\vartheta$ below come from lower bounds for Hermite functions. At $x=0$ the functions $h_n$ of even
index $n\asymp M$ have magnitude of order $M^{-1/4}$. Near a turning point at least $cM^{1/3}$
functions in the block have magnitude at least $cM^{-1/12}$ simultaneously.

\emph{Oscillatory block, $\omega=1$, $\vartheta=1/4$.} Take $x_0=0$ and $J=\{k:\ M\le k\le2M,\ k\equiv
r\ (\bmod 2)\}$, so $|J|\ge M/2$. For $k\in J$ the index $k-r$ is even and comparable to $M$. Thus
\eqref{eq:herder-derivative-identity}, \eqref{eq:herder-factorial-comparison} and \cite[(2.2),
(2.3)]{HerMinCompanion} yield $d_k(0)\ge cM^{R-1/4}$. The exponents are $R+3/4-1/p=\eta_a$ and
$R+3/4-\mu-1/s=-\gamma_a$, giving the first bound in \eqref{eq:allmap-lower-block}.

\emph{Turning point block, $\omega=1/3$, $\vartheta=1/12$.} Let $\kappa\in(0,1)$, $c_{A}>0$ and the
integer $N_A$ be the absolute constants of \cite[Lemma~5.1]{HerMinCompanion}, which applies for $M\ge
N_A$. Take $M\ge\max\{N_A,r\}$ and let $E_0=\{M,\ldots,2M-1\}$ consist of $M$ integers in $[M,3M]$. By
\cite[Lemma~5.1\,(ii)]{HerMinCompanion} there are a set $W\subset E_0$ with $|W|\ge\kappa M^{1/3}$ and
a point $x_W$ such that $|h_n(x_W)|\ge c_{A}M^{-1/12}$ for all $n\in W$. Put $J=W+r\subset[M,3M]$. Then
$|J|=|W|\ge\kappa M^{1/3}$, and Lemma~\ref{lem:herder-derivative-identity} and
\eqref{eq:herder-factorial-comparison} give $d_k(x_W)\ge cM^{R-1/12}$ for $k\in J$. The exponents are
$R+1/4-1/(3p)=\eta_b$ and $R+1/4-\mu-1/(3s)=-\gamma_b$, yielding the second bound in
\eqref{eq:allmap-lower-block}.

\emph{Doubly critical point.} Let $p=s=4/3$, take $M\ge2r$ sufficiently large and put $J=\{k:\ M+r\le
k<2M+r\}\subset[M,3M]$. By Lemma~\ref{lem:dense-shell} with $q=4$ and $E=\{M,\ldots,2M-1\}$ there is a
point $x_0$ at which $\sum_{k\in J}|h_{k-r}(x_0)|^4\ge c\log M$. On $J$ we have $a_{k,r}\ge M^R$, so
the vector $d=(d_k(x_0))_{k\in J}$ satisfies $\|d\|_{\ell_4}\ge cM^R(\log M)^{1/4}$. Put
$\varrho=\min\{\delta,(3M+1)^{-\mu}\}$ and $\varphi_k=\varrho d_k^3\|d\|_{\ell_4}^{-3}$. Then
$\|\varphi\|_{\ell_{4/3}}=\varrho$ and
\[
 D_r(\delta)\ge\sum_{k\in J}\varphi_k d_k(x_0)=\varrho\|d\|_{\ell_4}
 \ge c\varrho M^R(\log M)^{1/4}.
\]
For $M=\lceil\delta^{-1/\mu}\rceil$ we have $\varrho\ge c\delta$, $\delta
M^R\ge\delta^{1-R/\mu}=\delta^{\lambda/\mu}$ and $\log M\ge cL_\delta$.
\end{proof}

For finite $\Omega\subset\N_0$ (possibly empty) and for $\Omega=\N_0$ we also use the modulus of
indistinguishability based on $\Omega$,
\begin{equation}\label{eq:allmap-modulus-omega}
 D_\Omega(\delta)=\sup\{\|f^{(r)}\sqrt w\|_\infty:
 f\in W_s^\mu,\ P_\Omega Gf\in\ell_p,
 \ \|P_\Omega Gf\|_{\ell_p}\le\delta\},
\end{equation}
where $P_{\N_0}$ is the identity. In particular, $D_{\N_0}=D_r$.

\begin{lemma}[reduction to the modulus of indistinguishability]\label{lem:allmap-reduction}
Suppose $r\ge1$, $\mu>\chi(s)+r/2$ and $1\le p,s\le\infty$. Let $\Omega\subset\N_0$ be finite (possibly
empty) or equal to $\N_0$. For $\Omega=\N_0$ set $\mathcal E_{\N_0}^{(r)}=\Eall$. Then
\begin{equation}\label{eq:allmap-reduction}
 D_\Omega(\delta)\le\mathcal E_\Omega^{(r)}(\delta)\le2D_\Omega(\delta),
\end{equation}
and both quantities are finite.
\end{lemma}

\begin{proof}
These inequalities correspond to Theorems~2.1 and~2.2 of \cite{MicchelliRivlin1985} for the convex
symmetric set $W_s^\mu$, information $P_\Omega G$ and operator $f\mapsto f^{(r)}$. Since the noise
there is measured in the data space norm, we give both arguments.

Let $f$ be admissible for $D_\Omega(\delta)$. The inputs $f$ and $-f$ with noise $-P_\Omega Gf$ and
$P_\Omega Gf$ give the same zero data. For any operator $\psi$ and $\psi_0=\psi(0)$,
\[
 2\|f^{(r)}\sqrt w\|_\infty
 \le\|(f^{(r)}-\psi_0)\sqrt w\|_\infty+\|(f^{(r)}+\psi_0)\sqrt w\|_\infty,
\]
The right-hand side is at most twice the error of $\psi$. Taking the supremum over $f$ and the infimum
over $\psi$ gives the left inequality.

For data $y\in\ell_{\max\{p,2\}}$ let $F_y$ consist of all $f\in W_s^\mu$ such that
$P_\Omega(Gf-y)\in\ell_p$ and $\|P_\Omega(Gf-y)\|_{\ell_p}\le\delta$. The function $f$ generating the
data $y=Gf+\xi$ belongs to $F_y$. For finite $\Omega$ the set $F_y$ depends only on $P_\Omega y$. If
$f,h\in F_y$, then $\tilde f=(f-h)/2\in W_s^\mu$ and $\|P_\Omega G\tilde f\|_{\ell_p}\le\delta$, so
\begin{equation}\label{eq:allmap-diameter}
 \|(f^{(r)}-h^{(r)})\sqrt w\|_\infty=2\|\tilde f^{(r)}\sqrt w\|_\infty\le2D_\Omega(\delta).
\end{equation}
By Theorem~\ref{thm:herder-tail-law} the derivative of each $f\in W_s^\mu$ belongs to $C_w(\R)$, and
the entire derivative class is bounded in $\|\cdot\sqrt w\|_\infty$ by \eqref{eq:allmap-head-tail}. Map
the data $y$ to $h_y^{(r)}$ for some $h_y\in F_y$ chosen using $P_\Omega y$, and to zero if $F_y$ is
empty. By \eqref{eq:allmap-diameter} this operator has error at most $2D_\Omega(\delta)$, proving the
right inequality. Finally, $D_\Omega(\delta)\le U<\infty$, so $\mathcal E_\Omega^{(r)}(\delta)$ is
finite as well.
\end{proof}

\emph{Proof idea for Theorem~\ref{thm:all-map}.} By Lemma~\ref{lem:allmap-reduction} the minimax error
is comparable to $D_r(\delta)$, so it suffices to estimate $D_r(\delta)$. For the upper bound we use
the diagonal method of Theorem~\ref{thm:diagonal} in regions~I and~IV and at the double point, and
Lemma~\ref{lem:allmap-upper} in the mixed regions and on single critical lines. For the lower bound
Lemma~\ref{lem:allmap-lower-blocks} with $M=\lceil M_a\rceil$ and $M=\lceil M_b\rceil$ gives
$\delta^{e_a}$ and $\delta^{e_b}$, with an additional factor $L_\delta^{1/4}$ at the double point. The
inequality $\beta/(\alpha+\beta)\le e_*$ and its equality cases follow from monotonicity of
$t/(t+\eta)$.

\begin{proof}[Proof of Theorem~\ref{thm:all-map}]
\emph{Comparison of exponents.} Using $\chi(t)=\max\{a(t),b(t)\}$ for $t=s$ and $t=p$ gives
$\beta=\min\{\gamma_a,\gamma_b\}$ and $\alpha=\max\{\eta_a,\eta_b\}$. All $\gamma_j,\eta_j$ are
positive by the paragraph on balancing exponents. The function $t\mapsto t/(t+\eta)$ increases in $t>0$
and decreases in $\eta>0$, so for both $j\in\{a,b\}$
\[
 \frac\beta{\alpha+\beta}\le\frac{\gamma_j}{\gamma_j+\alpha}\le\frac{\gamma_j}{\gamma_j+\eta_j}=e_j,
\]
and $\beta/(\alpha+\beta)\le e_*$. Equality holds if a single index $j$ gives both $\gamma_j=\beta$ and
$\eta_j=\alpha$. For $p,s>4/3$ take $j=a$, and for $p,s<4/3$ take $j=b$. For $s=4/3$ we have
$\gamma_a=\gamma_b=\lambda$, so choose the index attaining $\alpha$. For $p=4/3$ we have
$\eta_a=\eta_b=R$, so choose the index attaining $\beta$. Now let $p<4/3<s$. Then $a(s)>b(s)$ and
$a(p)<b(p)$, hence $\gamma_a=\beta<\gamma_b$ and $\eta_b=\alpha>\eta_a$. For $j=a$ the first inequality
in the chain is an equality and the second is strict. For $j=b$ the first is strict. Thus
$\beta/(\alpha+\beta)<e_*$. The case $s<4/3<p$ follows by interchanging $a$ and $b$.

\emph{Upper and lower bounds.} Lemma~\ref{lem:allmap-reduction} gives $\Eall(\delta)\asymp
D_r(\delta)$. If $p,s$ lie strictly on the same side of $4/3$ or $p=s=4/3$, Theorem~\ref{thm:diagonal}
yields the upper bound. Indeed, diagonal methods are recovery operators, so
\[
 \Eall(\delta)\le\Ediag(\delta),
\]
and by Theorem~\ref{thm:diagonal} and the exponent comparison just proved, $\Ediag$ has order
$\delta^{e_*}$ for $p,s\ne4/3$ and $\delta^{\lambda/\mu}L_\delta^{1/4}$ for $p=s=4/3$ (where
$e_*=\lambda/\mu$). In the remaining cases Lemma~\ref{lem:allmap-upper} gives the upper bound.

For the lower bound take in \eqref{eq:allmap-lower-block} the values $M=\lceil M_j\rceil$,
$j\in\{a,b\}$. For small $\delta$ we have $M\ge M_0$, and by \eqref{eq:allmap-balance-j}
\[
 M^{-\gamma_j}\ge(2M_j)^{-\gamma_j}\ge c\delta^{e_j},\qquad \delta M^{\eta_j}\ge\delta^{e_j}.
\]
Thus $D_r(\delta)\ge c\max\{\delta^{e_a},\delta^{e_b}\}=c\delta^{e_*}$. At the double point
$a(4/3)=b(4/3)=0$, so $e_*=\lambda/\mu$ and \eqref{eq:allmap-lower-critical} supplies the factor
$L_\delta^{1/4}$. Elsewhere both bounds are pure powers, hence there is no logarithm on a single
critical line. The choice of branch according to the sign of $\Lambda$ follows from
\eqref{eq:allmap-exponent-identities}.

\emph{Part (ii), comparison of orders.} Theorem~\ref{thm:diagonal} gives
$\Ediag(\delta)\asymp\delta^{\beta/(\alpha+\beta)}L_\delta^{(\alpha u+\beta v)/(\alpha+\beta)}$. In the
open mixed regions $u=v=0$, and by (i) $\Eall(\delta)\asymp\delta^{e_*}$, so $\Ediag(\delta)\ge
c\delta^{-\varepsilon}\Eall(\delta)$ with $\varepsilon=e_*-\beta/(\alpha+\beta)>0$. For $s=4/3$,
$p\ne4/3$ we have $u=1/4$, $v=0$, while for $p=4/3$, $s\ne4/3$ we have $u=0$, $v=1/4$. Thus the powers
of $L_\delta$ are $\alpha/(4(\alpha+\beta))>0$ and $\beta/(4(\alpha+\beta))>0$, respectively, whereas
$\Eall$ has no logarithmic factor on single critical lines. In regions~I and~IV we have $u=v=0$, so the
exponent of $L_\delta$ in $\Ediag$ is zero. At the double point $u=v=1/4$ and this exponent equals
$(\alpha+\beta)/(4(\alpha+\beta))=1/4$, as for $\Eall$ in (i). Together with $\beta/(\alpha+\beta)=e_*$
and (i), this proves equality of the orders of $\Ediag$ and $\Eall$ in these three cases.
\end{proof}

\subsection{An explicit linear method}\label{sec:explicit-method}
In the proof of Lemma~\ref{lem:allmap-upper} each point $x$ has its own interval $E$ of indices on
which we use the noise constraint (Appendix~\ref{app:allmap-upper}). This gives the desired error
bound, but the result need not be continuous. As $x$ varies, the interval $E$ can change abruptly. We
therefore recover the derivative by a convex combination of finite sums over index intervals, with
weights depending continuously on $x$.

For an index interval $J$ let $q_J(x)$ bound the error of the partial sum $\sum_{k\in
J}y_{k}P_{k}^{(r)}(x)$ at $x$ as specified in \eqref{eq:explicit-score} below. We average the sums over
all intervals for which $q_J(x)$ differs from the minimum by less than $\delta$. The weights depend
continuously on $x$ and are independent of the data $y$.

More precisely, let $N\ge2$, $0<\delta<1$, $I_N=\{k:r\le k<N\}$, and let $\mathcal J_N$ consist of the
empty set and all nonempty integer intervals in $I_N$. The empty set discards every coefficient below
$N$. The first term of $q_J$ bounds noise amplification on the retained coefficients and the second
accounts for the omitted coefficients below $N$,
\begin{align}
 q_J(x)&=\delta\|(d_k(x))_{k\in J}\|_{\ell_{p/(p-1)}}
 +\|(\langle k\rangle^{-\mu}d_k(x))_{k\in I_N\setminus J}\|_{\ell_{s/(s-1)}},
 \qquad b_N(x)=\min_{J\in\mathcal J_N}q_J(x),\label{eq:explicit-score}\\
 z_J(x)&=(b_N(x)+\delta-q_J(x))_+,\qquad
 \vartheta_J(x)=\frac{z_J(x)}{\sum_{H\in\mathcal J_N}z_H(x)}.
 \label{eq:explicit-weights}
\end{align}
Here $t_+=\max\{t,0\}$ and the norm of an empty sequence is zero. The exponents $p/(p-1)$ and $s/(s-1)$
follow the conventions of Section~\ref{prelim}. The tolerance $+\delta$ ensures positive weight for a
minimizing interval. Other weights decrease continuously to zero at the tolerance boundary. With these
weights the recovered derivative is
\begin{equation}\label{eq:explicit-method}
 A_{N,\delta}(y)(x)=\sum_{J\in\mathcal J_N}\vartheta_J(x)
                         \sum_{k\in J}{y_{k}P_k^{(r)}(x)}.
\end{equation}
To state the error bound put $\varkappa=\frac14\mathbf1_{\{p=s=4/3\}}$ and
$\varepsilon_\delta=\delta^{e_*}L_\delta^\varkappa$.
\begin{proposition}\label{prop:explicit-method}
Let $r\ge1$, $\mu>\chi(s)+r/2$ and $1\le p,s\le\infty$. Formula~\eqref{eq:explicit-method} defines a
linear operator $\ell_{\max\{p,2\}}\to C_w(\mathbb R)$ using only coefficients with $k<N$. Uniformly
for $N\ge2$ and $0<\delta<1$,
\begin{equation}\label{eq:explicit-rate}
 e_\delta(W_s^\mu,A_{N,\delta},C_w(\mathbb R),\ell_p)
 \le C\{\varepsilon_\delta+N^{-\beta}(\log(\mathrm eN))^u\}.
\end{equation}
For
\begin{equation}\label{eq:explicit-Ndelta}
 N_\delta=\max\{2,\lceil\delta^{-e_*/\beta}
                        L_\delta^{(u-\varkappa)/\beta}\rceil\}
\end{equation}
the method attains the order of $\Eall(\delta)$ as $\delta\downarrow0$.
\end{proposition}

\emph{Proof idea.} For each interval $J$ the error of the sum over $J$ relative to the truncated
derivative is bounded by $q_J(x)$, accounting for noise on $J$ and omitted coefficients below $N$. We
average with continuous, data-independent weights supported on intervals satisfying
$q_J(x)<b_N(x)+\delta$. Thus the error is at most $b_N(x)+\delta$ plus the series remainder from index
$N$ onwards. We bound $b_N(x)$ using the intervals from the proof of Lemma~\ref{lem:allmap-upper} in
the mixed regions and on single critical lines, and an initial segment of length $O(t_\delta)$
elsewhere.

\begin{proof}
First, the weighted average \eqref{eq:explicit-method} is continuous for any data. For fixed $J$ each
term of $q_J(x)$ is the norm of a finite vector whose entries depend continuously on $x$ and are of the
form $d_k(x)$ or $\langle k\rangle^{-\mu}d_k(x)$. Thus $q_J(x)$ is continuous in $x$ even for the
maximum norm. The minimum $b_N(x)$ of finitely many continuous functions is continuous as well. For a
minimizing $J$ we have $z_J=\delta$, so the denominator in \eqref{eq:explicit-weights} is at least
$\delta>0$. The weights are continuous, nonnegative, sum to one and are independent of $y$. Thus the
method is linear on the entire data space. Each $P_k^{(r)}\sqrt w$ is bounded, the weights lie in
$[0,1]$ and the sums are finite. Hence the weighted output is bounded and the method takes values in
$C_w(\mathbb R)$.

To estimate the error, first compare the interval sum with the derivative of $S_{N-1}f$ and then add
the remainder. For $y_k=f_k+\xi_k$ the difference of the two partial sums multiplied by $\sqrt{w(x)}$
is
\[
 -\sum_{k\in J}\xi_k P_k^{(r)}(x)\sqrt{w(x)}
 +\sum_{k\in I_N\setminus J} f_k P_k^{(r)}(x)\sqrt{w(x)} .
\]
H\"older's inequality bounds the absolute value of the first sum by the first term of $q_J(x)$ since
$\|\xi\|_{\ell_p}\le\delta$. For the second sum apply H\"older's inequality to $\langle k\rangle^\mu
f_k$ and $\langle k\rangle^{-\mu}P_k^{(r)}(x)\sqrt{w(x)}$. The constraint defining $W_s^\mu$ gives the
second term of $q_J(x)$. Thus
\[
 \left|\left((S_{N-1}f)^{(r)}-\sum_{k\in J}{y_{k}P_k^{(r)}}\right)(x)\sqrt{w(x)}\right|
 \le q_J(x).
\]
Only intervals $J$ whose bound $q_J(x)$ differs from the minimum $b_N(x)$ by less than $\delta$ have
positive weight. Indeed, $\vartheta_J(x)>0$ implies $q_J(x)<b_N(x)+\delta$. Since the weights sum to
one, the error of the average relative to $(S_{N-1}f)^{(r)}$ is at most $b_N(x)+\delta$, where $b_N(x)$
is the smallest interval bound and $\delta$ the averaging tolerance. The third term $B_{N-1,r,s}$
bounds the contribution of all indices $k\ge N$ by Theorem~\ref{thm:herder-tail-law}. We obtain
\begin{equation}\label{eq:explicit-basic}
 |(f^{(r)}-A_{N,\delta}(y))(x)|\sqrt{w(x)}
 \le b_N(x)+\delta+B_{N-1,r,s}.
\end{equation}
We now bound the minimum $b_N(x)$ using the coefficient sets constructed earlier. We show that
$b_N(x)\le C\varepsilon_\delta$. To compare with sets unrestricted by $k<N$, for
$E\subset\{r,r+1,\ldots\}$ put
\[
 Q_E(x)=\delta\|(d_k(x))_{k\in E}\|_{\ell_{p/(p-1)}}
 +\|(\langle k\rangle^{-\mu}d_k(x))_{k\ge r,k\notin E}\|_{\ell_{s/(s-1)}}.
\]
In the mixed regions and on single critical lines the proof of Lemma~\ref{lem:allmap-upper} gives
$Q_E(x)\le C\delta^{e_*}$ for an empty set, initial segment or interval $E$ depending on $x$. The
passage from $\Phi_x,\Psi_x$ to the exact $d_k$ follows from $a_{n+r,r}\le(2r)^R\langle n\rangle^R$ and
$\langle n+r\rangle^{-\mu}\le\langle n\rangle^{-\mu}$ for $\mu>0$. If $p,s$ lie strictly on the same
side of $4/3$ or $p=s=4/3$, take $E=\{r,\ldots,n_\delta\}$ with $n_\delta\asymp t_\delta$ from
\eqref{eq:diag-N}. The noise kernel and remainder estimates give
\[
 Q_E(x)\le\delta K_{n_\delta,r,p}+B_{n_\delta,r,s}
 \le C\delta^{\beta/(\alpha+\beta)}
 L_\delta^{(\alpha u+\beta v)/(\alpha+\beta)}
 =C\varepsilon_\delta,
\]
since here $e_*=\beta/(\alpha+\beta)$ and either $u=v=0$ or $u=v=1/4$. In every case the intersection
$J=E\cap I_N$ is empty or an interval, so $J\in\mathcal J_N$. Restricting both norms to subsets gives
$b_N\le q_J\le Q_E$. This proves the estimate for small $\delta$. For $\delta$ bounded away from zero
take $J=\varnothing$. By \eqref{eq:finite-duality} we have $q_\varnothing(x)\le U<\infty$ (see
\eqref{eq:allmap-head-tail}), while $\varepsilon_\delta$ is bounded away from zero.

We combine the estimates and choose the number of coefficients. Since $0<e_*<1$, we have
$\delta\le\varepsilon_\delta$. Together with $B_{N-1,r,s}\le CN^{-\beta}(\log(\mathrm eN))^u$ this
proves \eqref{eq:explicit-rate}, absorbing the finitely many small values of $N$ into the constant. For
the choice \eqref{eq:explicit-Ndelta} we have $\log(\mathrm eN_\delta)\asymp L_\delta$ and
$N_\delta^{-\beta}(\log(\mathrm eN_\delta))^u\le C\varepsilon_\delta$. Theorem~\ref{thm:all-map} proves
order optimality. At the double point $u=\varkappa$ and $e_*/\beta=1/\mu$, so
$N_\delta\asymp\delta^{-1/\mu}$.

Finally, monotonicity of $\Eall$ and finiteness of $U$ extend $\Eall(\delta)\asymp\varepsilon_\delta$
from small $\delta$ to the entire interval $0<\delta<1$.
\end{proof}

\paragraph{Arithmetic operation count.}
We count each addition, subtraction, multiplication, division, comparison, square root, exponential and
logarithm as one operation. Let $N\ge r+3$ and $m=N-r$. We compute $h_0(x),\ldots,h_{m-1}(x)$ by the
three-term recurrence and $q_J(x)$ for all $m(m+1)/2$ nonempty intervals using partial sums and maxima.
Precomputing the constants independent of $x$ and $y$ takes at most $3r+13m-6$ operations. Evaluating
$A_{N,\delta}(y)(x)$ at one point $x$ then requires at most
\[
 10m^2+30m+1
\]
operations for all $1\le p,s\le\infty$. In particular, for $N=N_\delta$ the cost per point is
$O(N_\delta^2)$ operations.

\section{Arbitrary finite information}\label{sec:finite-information}

How many coefficients suffice to retain the optimal order for the full sequence? Recall the quantities
$\mathcal E_\Omega^{(r)}(\delta)$, $R_{N,\delta}^{(r)}$ and $N_{\min}^{(r)}(\delta;K)$ defined in
\eqref{eq:psi-radius} and \eqref{eq:psi-Nmin}. With finite information the omitted remainder
contributes an additional error.

\begin{theorem}[finite information]\label{thm:finite-info}
Let $r\ge1$ be an integer, $\mu>\chi(s)+r/2$, $1\le p,s\le\infty$ and $\beta>0$. Uniformly for $N\ge2$
and $0<\delta<1$,
\begin{equation}\label{eq:finite-radius}
 R_{N,\delta}^{(r)}\asymp
 \Eall(\delta)+N^{-\beta}(\log(\mathrm eN))^u.
\end{equation}
The lower bound holds for every set with $|\Omega|\le N$ and every algorithm. The method $A_{N,\delta}$
in \eqref{eq:explicit-method} applied to the initial segment $\Omega_N=\{0,\ldots,N-1\}$ attains the
upper bound in order.

For each sufficiently large fixed $K$ and all sufficiently small $\delta$, the set in
\eqref{eq:psi-Nmin} is nonempty and
\begin{equation}\label{eq:Nmin}
 N_{\min}^{(r)}(\delta;K)\asymp
 \delta^{-e_*/\beta}L_\delta^{(u-\varkappa)/\beta},
 \qquad u=\frac14\mathbf1_{\{s=4/3\}},\quad
 \varkappa=\frac14\mathbf1_{\{p=s=4/3\}}.
\end{equation}
The lower bound on the number of coefficients holds for every fixed $K>0$ whenever
$N_{\min}^{(r)}(\delta;K)$ is defined. The smallness threshold for $\delta$ may depend on $K$. For
$p=s=4/3$ the logarithms cancel and $N_{\min}^{(r)}(\delta;K)\asymp\delta^{-1/\mu}$.
\end{theorem}

For the lower bound we show that every choice of $N$ indices leaves a sufficiently large remainder.

\begin{lemma}[unused coefficients]\label{lem:finfo-unread}
Let $r\ge1$ and $\mu>\chi(s)+r/2$. For every integer $N\ge2$, every $\Omega\subset\N_0$ with
$|\Omega|\le N$ and every $\delta$ we have the uniform bound
\[
 D_\Omega(\delta)\ge cN^{-\beta}(\log(\mathrm eN))^u.
\]
\end{lemma}

\begin{proof}
Fix an integer $N_0\ge\max\{2r,3\}$ such that Lemma~\ref{lem:dense-shell} applies for $M\ge N_0$ and
put $M=\max\{N,N_0\}$. After we remove from the block $J=\{M+r,\ldots,3M+r\}$ all indices in $\Omega$, at least $M+1$
indices remain. Thus $E=\{k-r:k\in J\setminus\Omega\}\subset[M,3M]$ and $|E|\ge M$.

For real $\varphi_k$ with $\|(\varphi_k)_{k\in J\setminus\Omega}\|_{\ell_s}\le1$ the polynomial
\[
 g=\sum_{k\in J\setminus\Omega}\langle k\rangle^{-\mu}\varphi_{k}P_k
\]
belongs to $W_s^\mu$ and gives zero data on $\Omega$. It is admissible for $D_\Omega(\delta)$ for every
$\delta$. By \eqref{eq:herder-derivative-identity} and \eqref{eq:herder-factorial-comparison},
\[
 g^{(r)}(x)\sqrt{w(x)}
 =\sum_{k\in J\setminus\Omega}\varphi_k\langle k\rangle^{-\mu}a_{k,r}h_{k-r}(x),
 \qquad \langle k\rangle^{-\mu}a_{k,r}\asymp M^{-\lambda}.
\]
Let $q$ be conjugate to $s$, including $q=\infty$ for $s=1$ and $q=1$ for $s=\infty$. Duality
\eqref{eq:finite-duality} and Lemma~\ref{lem:dense-shell} give
\[
 D_\Omega(\delta)\ge cM^{-\lambda}
 \sup_x\Bigl(\sum_{n\in E}|h_n(x)|^q\Bigr)^{1/q}
 \ge cM^{-\beta}(\log M)^u.
\]
For $q=\infty$ the sum denotes a maximum. Since $N\le M\le(N_0/2)N$ and $M\ge3$, the lower bound
$cM^{-\beta}(\log M)^u$ implies $cN^{-\beta}(\log(\mathrm eN))^u$ after adjustment of the constant.
\end{proof}

\emph{Proof idea for Theorem~\ref{thm:finite-info}.} We combine two lower bounds for the radius. First,
$\mathcal E_\Omega^{(r)}\ge\Eall$ because an algorithm based on $\Omega$ is admissible for full
information. Second, $\mathcal E_\Omega^{(r)}\ge D_\Omega\ge
cN^{-\beta}(\log(\mathrm eN))^u$ because any $N$ indices leave at least half the block $M+r\le
k\le3M+r$ unused for $M\asymp N$, and Lemma~\ref{lem:dense-shell} applies to any such subset
(Lemma~\ref{lem:finfo-unread}). The explicit linear method on an initial segment gives the upper bound.
To find the order of $N^{(r)}_{\min}$ we invert $N^{-\beta}(\log(\mathrm eN))^u\asymp\Eall(\delta)$,
determining the power of $N$ from that of $\delta$ and replacing $\log N$ by $L_\delta$.

\begin{proof}[Proof of Theorem~\ref{thm:finite-info}]
Put $T(t)=t^{-\beta}(\log(\mathrm et))^u$, $t\ge1$. By \eqref{eq:psi-low}, the reduction
\eqref{eq:allmap-reduction} and Lemma~\ref{lem:finfo-unread}, for $|\Omega|\le N$ we have $\mathcal
E_\Omega^{(r)}(\delta)\ge\Eall(\delta)$ and $\mathcal E_\Omega^{(r)}(\delta)\ge cT(N)$. Hence
\[
 \mathcal E_\Omega^{(r)}(\delta)\ge
 c\{\Eall(\delta)+T(N)\}.
\]
Taking the infimum over $\Omega$ gives the lower bound for the radius.

For the upper bound take $\Omega_N=\{0,\ldots,N-1\}$ and the operator $A_{N,\delta}$ in
(\ref{eq:explicit-method}) of Proposition~\ref{prop:explicit-method}. It uses only these data. By
\eqref{eq:explicit-rate} and the relation $\varepsilon_\delta\asymp\Eall(\delta)$ for every
$0<\delta<1$ (end of the proof of Proposition~\ref{prop:explicit-method}), for all $N\ge2$ we obtain
\[
 R_{N,\delta}^{(r)}\le\mathcal E_{\Omega_N}^{(r)}(\delta)
 \le e_\delta(W_s^\mu,A_{N,\delta},C_w(\mathbb R),\ell_p)
 \le C\{\Eall(\delta)+T(N)\}.
\]
This proves \eqref{eq:finite-radius}.

We invert this bound with respect to $N$. Put $N_*=\delta^{-e_*/\beta}L_\delta^{(u-\varkappa)/\beta}$.
Since $e_*>0$ and $u-\varkappa\ge0$, we have $N_*>1$. By \eqref{eq:log-L} for small $\delta$ we have
$\log(\mathrm eN_*)\asymp L_\delta$, and Theorem~\ref{thm:all-map} gives
$\Eall(\delta)\asymp\delta^{e_*}L_\delta^{\varkappa}$. Hence for small $\delta$
\begin{equation}\label{eq:finfo-TNstar}
 T(N_*)\asymp\delta^{e_*}L_\delta^{\varkappa}\asymp\Eall(\delta).
\end{equation}

For sufficiency take $N=\lceil N_*\rceil$. Then $2\le N<2N_*$ and $T(N)\le(1+\log2)^{u}T(N_*)$. By
\eqref{eq:finite-radius} and \eqref{eq:finfo-TNstar} there exists $K_0>0$ depending only on the problem
parameters such that $R_{N,\delta}^{(r)}\le K_0\Eall(\delta)$ for all sufficiently small $\delta$. Thus
for every $K\ge K_0$ the set in \eqref{eq:psi-Nmin} is nonempty and $N_{\min}^{(r)}(\delta;K)<2N_*$.

For necessity fix $K>0$. If $R_{N,\delta}^{(r)}\le K\Eall(\delta)$, then the lower bound for the radius
and \eqref{eq:finfo-TNstar} give, for small $\delta$,
\[
 T(N)\le C_K\delta^{e_*}L_\delta^{\varkappa}.
\]
For $N\le\delta^{-e_*/(2\beta)}$ the left-hand side is at least $\delta^{e_*/2}$, while
$\delta^{-e_*/2}L_\delta^{-\varkappa}\to\infty$. Hence for $0<\delta<\delta_K$ with some $\delta_K>0$
depending on $K$ we necessarily have $N>\delta^{-e_*/(2\beta)}$. By \eqref{eq:log-L-below} we then have
$\log(\mathrm eN)\ge cL_\delta$, and the same bound on $T(N)$ gives
\[
 N^{-\beta}\le C_K\delta^{e_*}L_\delta^{\varkappa-u}
 =C_{K}N_*^{-\beta},\qquad N\ge c_{K}N_*.
\]
This holds for every admissible value in \eqref{eq:psi-Nmin} of the index $N$ and hence for the
minimum. Together with sufficiency this proves \eqref{eq:Nmin} for each fixed $K\ge K_0$ and
$\delta<\delta_K$. For $p=s=4/3$ we have $u=\varkappa=1/4$, $\beta=\lambda$ and $e_*=\lambda/\mu$, so
$N_*=\delta^{-1/\mu}$.
\end{proof}

\begin{remark}\label{rem:exact-l1-l2-threshold}
We state without proof the exact radius for $s=1$, $p=2$ and $\mu>\chi(1)+r/2$. Put
$u_k(x)=P_k^{(r)}(x)\sqrt{w(x)}$, $v_k=\langle k\rangle^\mu$ and $z_+=\max\{z,0\}$. For a finite
nonempty set $\Omega\subset\N_0$ define
\[
 \tau(x)=\sup_{k\notin\Omega}\frac{|u_k(x)|}{v_k},\qquad
 F_x(q)=q+\delta\bigl\|\bigl((|u_k(x)|-qv_k)_+\bigr)_{k\in\Omega}\bigr\|_{\ell_2},
 \quad q\ge\tau(x).
\]
The smallest minimizer $t(x)$ of $F_x$ on $[\tau(x),\infty)$ is continuous in $x$. The exact radius for $\Omega$ is
\[
 \mathcal E_\Omega^{(r)}(\delta)=D_\Omega(\delta)=\sup_{x\in\R}F_x(t(x))
\]
and is attained by the linear recovery operator
\[
 \psi(y)(x)\sqrt{w(x)}
 =\sum_{k\in\Omega}y_k\,\operatorname{sgn}(u_k(x))(|u_k(x)|-t(x)v_k)_+ .
\]
For fixed $x$, the existence of a linear rule with error equal to the modulus of indistinguishability
for a single linear functional follows from Corollary~(b) in \cite{MagarilOsipenko1991}.
\end{remark}

\section{Numerical example}\label{sec:herder-numerics}

Take $p=2$, $s=1$, $\mu=5/2$, $\delta=10^{-6}$ and $r=1,2$. These parameters lie in region~III of
Table~\ref{tab:phase}. By Theorem~\ref{thm:all-map} the ratio of the diagonal minimax error to the
unrestricted minimax error has order $\delta^{-1/68}$ for $r=1$ and $\delta^{-5/204}$ for $r=2$. We
compare three linear methods using the same index set $\Omega=\{0,1,\ldots,|\Omega|-1\}$, namely
truncation (the Fourier method), the explicit method $A_{N,\delta}$ with $N=|\Omega|$
(Proposition~\ref{prop:explicit-method}), and the optimal linear method of
Remark~\ref{rem:exact-l1-l2-threshold}. The choice $|\Omega|=133$ corresponds to truncation at
$N=\lceil t_\delta\rceil=132$ in Theorem~\ref{thm:diagonal}, while $|\Omega|=N_\delta$ from
\eqref{eq:explicit-Ndelta} equals $145$ for $r=1$ and $163$ for $r=2$. Let $m_k(x)$ be the multiplier
of $y_{k}P_{k}^{(r)}(x)$, with $m_k=0$ for $k\notin\Omega$. We set $d_k(x)=0$ for $k<r$ since $P_k^{(r)}=0$ there. The worst-case error at $x$ over
$W_1^{5/2}$ for $\|\xi\|_{\ell_2}\le\delta$ is the sum of the dual norms for the noise and the function
coefficients,
\[
 \delta\bigl\|(m_k(x)d_k(x))_{k\in\Omega}\bigr\|_{\ell_2}
 +\sup_{k\ge r}\frac{|1-m_k(x)|\,d_k(x)}{\langle k\rangle^{5/2}} .
\]
For truncation $m_k=1$ on $\Omega$, while for the explicit method $m_k=\sum_{J\ni k}\vartheta_J$. The
polynomial $F=134^{-5/2}P_{133}$ has a single nonzero coefficient $134^{-5/2}$, so the norm of $F$
defining the class is one and $F\in W_1^{5/2}$. For $F$ the second term becomes
$134^{-5/2}|1-m_{133}(x)|\,d_{133}(x)$.

\begin{table}[htbp]
\centering
\caption{Maximum errors on the grid for $p=2$, $s=1$, $\mu=5/2$, $\delta=10^{-6}$. All
methods use indices $0,\ldots,|\Omega|-1$. The column for $F$ gives the error on $F=134^{-5/2}P_{133}$
for both truncation and the explicit method, rounded to four significant figures. The other columns
give worst-case errors over $W_1^{5/2}$. The grid has $20001$ points on $|x|\le\sqrt{2N_\delta+1}+6$.
Doubling the grid resolution changes the values by less than $0.001\%$.}\label{tab:derivative-examples}
\renewcommand{\arraystretch}{1.3}
\begin{tabular}{cc|c|ccc}
\hline
 & & On $F$ & \multicolumn{3}{c}{Over $W_1^{5/2}$} \\ $r$ & $|\Omega|$ & Both methods & Truncation &
Explicit & Optimal \\
\hline
$1$ & $133$ & $4.885\cdot10^{-5}$ & $4.885\cdot10^{-5}$ & $4.885\cdot10^{-5}$ & $3.343\cdot10^{-5}$ \\
$1$ & $145$ & $2.725\cdot10^{-5}$ & $4.441\cdot10^{-5}$ & $4.441\cdot10^{-5}$ & $3.140\cdot10^{-5}$ \\
$2$ & $133$ & $7.899\cdot10^{-4}$ & $7.899\cdot10^{-4}$ & $7.899\cdot10^{-4}$ & $5.419\cdot10^{-4}$ \\
$2$ & $163$ & $4.654\cdot10^{-4}$ & $7.165\cdot10^{-4}$ & $7.165\cdot10^{-4}$ & $4.254\cdot10^{-4}$ \\
\hline
\end{tabular}
\end{table}

For each $|\Omega|$ in Table~\ref{tab:derivative-examples}, the maximum errors of truncation and the explicit method agree to four
significant figures both on $F$ and over the class. This numerical agreement does not imply equality of
the recovery operators. The decrease in error on $F$ in the rows with $|\Omega|=N_\delta$ is explained
by the inclusion of index $133$ in $\Omega$. Over the class, increasing the number of coefficients from
$133$ to $N_\delta$ reduces the error by a factor of only $1.10$. For the same $\Omega$ the optimal
method improves on truncation by a factor of $1.46$ for $|\Omega|=133$, and by factors of $1.41$ for
$r=1$ and $1.68$ for $r=2$ when $|\Omega|=N_\delta$. With just $133$ coefficients it is more accurate
than truncation and the explicit method with $N_\delta$ coefficients. The explicit method is designed
to attain the minimax order. Its asymptotic advantage, corresponding up to constants to factors of
$\delta^{-1/68}\approx1.23$ and $\delta^{-5/204}\approx1.40$, is not apparent in this example.

For a finite noise level $\delta$, the explicit method can outperform truncation in region~II\@. Take
$p=1$, $s=\infty$, $\mu=4$, $r=2$ and $\delta=10^{-6}$, giving $N_\delta=100$. The same duality
argument gives the worst-case error at $x$ over $W_\infty^4$,
\[
 \delta\max_{k}m_k(x)d_k(x)+\sum_{k\ge r}\frac{|1-m_k(x)|\,d_k(x)}{\langle k\rangle^{4}} .
\]
The computed maximum over $x$ for the explicit method $A_{100,\delta}$ is $7.05\cdot10^{-5}$.
Truncation with the same $100$ coefficients gives $1.026\cdot10^{-4}$, and truncation with the best
coefficient count ($77$) gives $9.70\cdot10^{-5}$. The explicit method improves on these errors by
factors of $1.46$ and $1.38$, respectively. At the points where truncation incurs its largest errors,
the explicit method discards almost all coefficients. In region~III the index set selected at $x$ in
the upper bound is an initial segment. In the example above, truncation and the explicit method give
nearly identical maximum errors at the same budget. In $33$ of the $41$ cases tested in region~III, the ratio of the maximum class error of truncation to that of the explicit method at the same $N_\delta$ differed from one by less than $10^{-4}$ ($p\in\{2,\infty\}$, $s=1$, $\mu\in\{3/2,5/2,4\}$,
$r=1,2$, $10^{-8}\le\delta\le10^{-3}$). In the remaining eight cases either $\mu=3/2$ or both
$\delta=10^{-3}$ and $N_\delta\le13$.

\begin{figure}[!ht]
\centering
\includegraphics[width=0.95\textwidth]{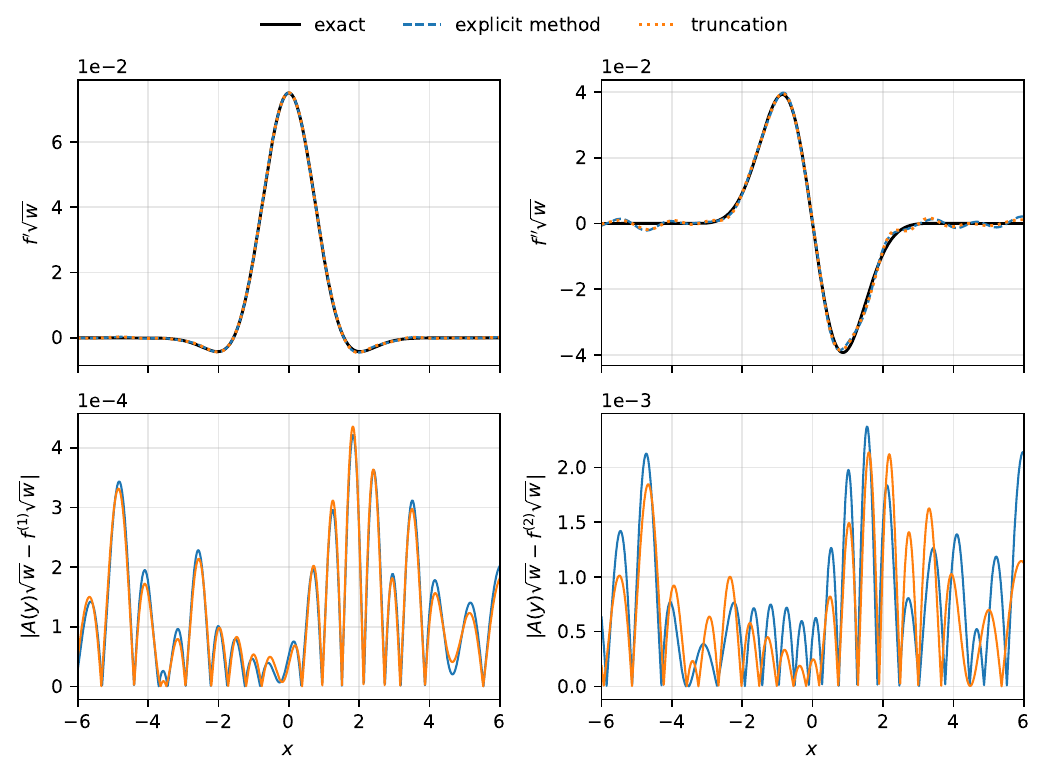}
\caption{Weighted derivatives $f'\sqrt w$ (left) and $f''\sqrt w$ (right) of
$f(x)=(2+\sin x)/Z$ and their recovery from noisy coefficients for $p=2$, $s=1$, $\mu=5/2$ and
$\delta=10^{-4}$. Top panels show the exact derivative, the explicit method and truncation. Bottom
panels show absolute errors.}\label{fig:derivative-recovery}
\end{figure}

Figure~\ref{fig:derivative-recovery} shows the exact and recovered derivatives of $f(x)=(2+\sin x)/Z$,
where $Z=\|(\langle k\rangle^{5/2}c_k)_{k\ge0}\|_{\ell_1}\approx13.334$ and $c_k$ are the
Fourier--Hermite coefficients of $2+\sin x$. The norm of $f$ defining $W_1^{5/2}$ is one. The exact
weighted derivatives are $f^{(r)}(x)\sqrt{w(x)}=e^{-x^2/2}(\sin x)^{(r)}/Z$. We take $p=2$, $s=1$,
$\mu=5/2$ and $\delta=10^{-4}$, with one noise realization satisfying $\|\xi\|_{\ell_2}=\delta$ for
each derivative. Truncation uses $N+1=27$ coefficients with $N=\lceil t_\delta\rceil=26$. The explicit
method uses $N_\delta=28$ for $r=1$ and $N_\delta=30$ for $r=2$. The maximum error of the explicit
method on $|x|\le6$ is $4.22\cdot10^{-4}$ for $r=1$ and $2.37\cdot10^{-3}$ for $r=2$, or $0.56\%$ and
$6.0\%$ of the respective peak values of $|f^{(r)}\sqrt w|$. For truncation with the same noise the
errors are $4.36\cdot10^{-4}$ and $2.14\cdot10^{-3}$.

\appendix

\section{Proof of Lemma~\ref{lem:allmap-upper}}\label{app:allmap-upper}

To estimate the series \eqref{eq:herder-derivative-series} we partition the indices after shifting by
$n=k-r$ via \eqref{eq:herder-derivative-identity}. We need norms of the sequences $(\langle
n\rangle^R|h_n(x)|)$ and $(\langle n\rangle^{-\lambda}|h_n(x)|)$ on the resulting sets. Fix $x\in\R$
and $m=\lfloor x^2/2\rfloor$. For any index set $E\subset\N_0$ use the norms $\Phi_x(E)$ and
$\Psi_x(E)$ defined before Lemma~\ref{lem:allmap-upper}. We choose $E$ depending on $x$ and $\delta$.
The intervals $[n',n'']$, $(n',n'']$ and $(n',\infty)$ denote the sets of integers $n\ge0$ they
contain. The parameter $\tau$ measures the distance from $m$ to the boundary separating two sets of
indices. It ranges from the transition width $m^{1/3}$ to $m$, so $m^{1/3}\le\tau\le m$. We use $G_t$
to bound in the $\ell_q$ norm, $q=t/(t-1)$, the part of $(h_n(x))$ with $m/2\le n\le m+\tau$, and $H_t$
to bound in the same norm the part with $m+\tau<n\le2m$ (see \eqref{eq:allmap-windows}). For $m\ge1$,
$m^{1/3}\le\tau\le m$ and $1\le t\le\infty$ we have
\begin{equation}\label{eq:allmap-profiles}
 G_t(\tau)=\begin{cases}
  \tau^{a(t)},&t>4/3,\\
  (1+\log(\tau/m^{1/3}))^{1/4},&t=4/3,\\
  m^{b(t)},&t<4/3,
 \end{cases}
 \qquad
 H_t(\tau)=\begin{cases}
  m^{a(t)},&t>4/3,\\
  (1+\log(m/\tau))^{1/4},&t=4/3,\\
  \tau^{a(t)},&t<4/3.
 \end{cases}
\end{equation}

\begin{lemma}[norms of parts of the series]\label{lem:profiles}
Let $r\ge1$ and $\mu>a(s)+r/2$, equivalently $\lambda>a(s)$. For $m\ge1$ and $m^{1/3}\le\tau\le m$,
\begin{align}
 \Phi_x(P_\tau)&\le Cm^R G_p(\tau), &
 \Psi_x(P_\tau)&\le Cm^{-\lambda}G_s(\tau),\label{eq:allmap-K1}\\
 \Phi_x((m+\tau,2m])&\le Cm^R H_p(\tau), &
 \Psi_x((m+\tau,\infty))&\le Cm^{-\lambda}H_s(\tau),\label{eq:allmap-K2}
\end{align}
where $P_\tau=[0,m+\tau]$.

For $m\ge0$ and $Y\ge\max\{2m,1\}$ we also have
\begin{equation}\label{eq:allmap-K3}
 \Phi_x((2m,Y])\le CY^{\eta_a},\qquad
 \Psi_x((Y,\infty))\le CY^{-\gamma_a}.
\end{equation}
The constants are independent of $x$, $m$, $\tau$ and $Y$.
\end{lemma}

\emph{Proof idea.} For $n\ge m$ the envelopes in Section~\ref{sec:herder-localization} give
$|h_n(x)|\le C\langle n\rangle^{-1/12}$ and, for $n>m$, $|h_n(x)|\le C(n-m)^{-1/4}$. For $n<m$ the
functions decay rapidly as $(m-n)/m^{1/3}$ increases. We estimate the norms of the relevant parts of
$(\langle n\rangle^R|h_n(x)|)$ and $(\langle n\rangle^{-\lambda}|h_n(x)|)$ by summing powers of these
bounds. Near $m$ we have a factor $m^{-1/12}$ for each of $O(m^{1/3})$ terms. Up to $2m$ we sum powers
$j^{-q/4}$ with $j=n-m$, while beyond $2m$ the resulting series converges for $\lambda>a(s)$.

\begin{proof}
For $n\ge m$, estimates \eqref{eq:herder-env} and \eqref{eq:herder-turning-cap} together with $x^2<2m+2$ imply
\begin{equation}\label{eq:allmap-pointwise}
 |h_n(x)|\le C\min\{\langle n\rangle^{-1/12},\max\{n-m,1\}^{-1/4}\}.
\end{equation}
In particular, for $n>2m$ and $n\ge1$ we have $|h_n(x)|\le Cn^{-1/4}$. Summing powers of $n^{R-1/4}$
and $n^{-\lambda-1/4}$ gives \eqref{eq:allmap-K3} since $R-1/4+(p-1)/p=\eta_a$ and
$-\lambda-1/4+(s-1)/s=-\gamma_a$. The series $\sum_{n>Y}n^{(-\lambda-1/4)s/(s-1)}$ in the second bound
converges because $(\lambda+1/4)s/(s-1)>1$ is equivalent to $\lambda>a(s)$. For $s=1$ we take a
supremum instead and use $\lambda+1/4>0$.

Let $m\ge1$, $q=t/(t-1)<\infty$ and $\sigma=q/4$. Estimates \eqref{eq:herder-forbidden-envelope} and
\eqref{eq:allmap-pointwise} give
\[
 \sum_{m/2\le n\le m+m^{1/3}}|h_n(x)|^q
 \le Cm^{-q/12}\left(m^{1/3}+\sum_{d\ge1}e^{-cq(d/m^{1/3})^{3/2}}\right)
 \le Cm^{(1-\sigma)/3}.
\]
For the remaining indices put $j=n-m$. For $m^{1/3}\le A\le B$ integral comparison gives
\[
 \sum_{A<j\le B}j^{-\sigma}\le C\begin{cases}
 B^{1-\sigma},&\sigma<1,\\
 1+\log(B/A),&\sigma=1,\\
 A^{1-\sigma},&\sigma>1.
 \end{cases}
\]
Substituting $(A,B)=(m^{1/3},\tau)$ and $(\tau,m)$ and using $(1-\sigma)/q=a(t)$ and $a(t)/3=b(t)$, we obtain
\begin{equation}\label{eq:allmap-windows}
 \|(h_n(x))_{m/2\le n\le m+\tau}\|_{\ell_q}\le CG_t(\tau),\qquad
 \|(h_n(x))_{m+\tau<n\le2m}\|_{\ell_q}\le CH_t(\tau).
\end{equation}
For $q=\infty$ the same bounds follow directly from \eqref{eq:allmap-pointwise} and
\eqref{eq:herder-forbidden-envelope}. On $[m/2,2m]$ the weights are comparable to $m^R$ and
$m^{-\lambda}$, respectively. The contribution of $n<m/2$ is exponentially small and is absorbed into
the right-hand sides of \eqref{eq:allmap-K1}. This proves \eqref{eq:allmap-K1} and the first bound in
\eqref{eq:allmap-K2}. For the second bound in \eqref{eq:allmap-K2}, combine the contribution of
$n\in(m+\tau,2m]$ from \eqref{eq:allmap-windows} with that of the remainder for $n>2m$ from
\eqref{eq:allmap-K3} with $Y=2m$, using $H_s(\tau)\ge m^{a(s)}$.\unskip\nobreak
\end{proof}

\emph{Proof idea for Lemma~\ref{lem:allmap-upper}.} At each $x$ we split the indices into two sets,
applying the constraint $\|(f_k)\|_{\ell_p}\le\delta$ on one and the definition of $W_s^\mu$ on the
other, as in \eqref{eq:allmap-read-set}. Lemma~\ref{lem:profiles} bounds both norms. When $m$ lies
between $M_{j_1}$ and $M_{j_2}$ we choose the boundary to balance the two power contributions, giving a
bound of order $\delta^{e_*}$. For smaller $m$ we use the noise constraint on the whole initial
segment, and for larger values we do not use it at all. On the critical lines a positive power of the
ratio between $m$ and one of the endpoints absorbs the logarithm.

\begin{proof}[Proof of Lemma~\ref{lem:allmap-upper}]
Let $f\in W_s^\mu$ with $\|(f_k)\|_{\ell_p}\le\delta$, and take $x$ and $m$ as above. Split the indices
into $r+E$ and its complement. Use the $\ell_p$ constraint on the former and the class condition for
$W_s^\mu$ on the latter. Identity \eqref{eq:herder-derivative-identity}, the bound
$a_{n+r,r}\le(2r)^R\langle n\rangle^R$ and H\"older's inequality give
\begin{equation}\label{eq:allmap-read-set}
 |f^{(r)}(x)|\sqrt{w(x)}
 \le(2r)^R\bigl(\delta\Phi_x(E)+\Psi_x(\N_0\setminus E)\bigr).
\end{equation}
Here we used $\mu>0$ and convergence of the differentiated series (Theorem~\ref{thm:herder-tail-law}).
For each $x$ it suffices to choose $E$ so that the right-hand side is at most $C\delta^{e_*}$ with a
constant independent of $x$. The set $E$ may depend on $x$ since we are estimating the modulus
$D_r(\delta)$. Section~\ref{sec:explicit-method} gives the continuous recovery operator. Since
$\lambda>\chi(s)\ge a(s)$, Lemma~\ref{lem:profiles} applies.

\emph{Choice of index set.} Recall that $\Delta=1/s-1/p$ (paragraph on balancing the exponents in
Section~\ref{sec:all-map}). The hypotheses imply $\Delta\ne0$. For $\Delta>0$ we have $s\le4/3\le p$,
and for $\Delta<0$ we have $p\le4/3\le s$.

For $\Delta>0$ we use the noise constraint on the initial segment $P_\tau$ and smoothness to its right.
In the open mixed region this gives contributions $\delta m^R\tau^{a(p)}$ and
$m^{-\lambda}\tau^{a(s)}$. The first increases with $\tau$ and the second decreases. For $\Delta<0$ the
roles reverse. We use the noise constraint on an interval to the right of $m+\tau$ and smoothness on
the initial segment and the far remainder. We fix the upper endpoint of this interval at $2M_a$ to
control the latter.

Order the indices $M_a$ and $M_b$ increasingly. Write $j_1,j_2$ for the labels $a,b$ in this order when
$\Delta>0$ and in reverse order when $\Delta<0$. Then $M_{j_1}<M_{j_2}$, $\alpha=\eta_{j_1}$ and
$\beta=\gamma_{j_2}$. Thus $j_1$ labels the lower endpoint of the main interval and $j_2$ the upper
endpoint.

First consider the main interval $M_{j_1}<m<M_{j_2}$. Choose $\tau$ by balancing the noise and
smoothness powers and check that the resulting boundary is admissible.

Put $\tau_*=(m^{-\mu}/\delta)^{1/\Delta}$. By \eqref{eq:allmap-exponent-identities},
\begin{equation}\label{eq:allmap-balance-range}
 \left(\frac{\tau_*}{m^{1/3}}\right)^\Delta
 =\left(\frac{M_b}m\right)^{\rho_b},\qquad
 \left(\frac m{\tau_*}\right)^\Delta=\left(\frac m{M_a}\right)^{\rho_a}.
\end{equation}
Thus $m^{1/3}<\tau_*<m$. Moreover,
\begin{equation}\label{eq:allmap-balance}
 \delta m^R\tau_*^{a(p)}=m^{-\lambda}\tau_*^{a(s)}
 =\delta^{-a(s)/\Delta}m^{-\Lambda/\Delta}=:\Theta(m).
\end{equation}
Both contributions now equal $\Theta(m)$. At the endpoints $\Theta(M_a)=\delta^{e_a}$ and
$\Theta(M_b)=\delta^{e_b}$. Since $\Theta$ is a power of $m$, its maximum occurs at an endpoint, and
hence $\Theta(m)\le\delta^{e_*}$ throughout the interval.

For $\Delta>0$ take $E=P_{\tau_*}$, and for $\Delta<0$ take $E=(m+\tau_*,2M_a]$. Estimates
\eqref{eq:allmap-K1}--\eqref{eq:allmap-K3} give, respectively,
\[
 \delta\Phi_x(E)+\Psi_x(\N_0\setminus E)\le C\begin{cases}
 \delta m^R G_p(\tau_*)+m^{-\lambda}H_s(\tau_*),&\Delta>0,\\
 \delta m^R H_p(\tau_*)+m^{-\lambda}G_s(\tau_*)+2\delta^{e_a},&\Delta<0.
 \end{cases}
\]
In the second case the complement of $E$ is $P_{\tau_*}\cup(2M_a,\infty)$. The additional terms are
bounded by $C(\delta M_a^{\eta_a}+M_a^{-\gamma_a})=2C\delta^{e_a}$. If $p,s\ne4/3$, then for $\Delta>0$
the first two terms are $\delta m^R\tau_*^{a(p)}$ and $m^{-\lambda}\tau_*^{a(s)}$ by
\eqref{eq:allmap-profiles}. For $\Delta<0$ they have the same form, with only the choice between $G_t$
and $H_t$ reversed. By \eqref{eq:allmap-balance} each term equals $\Theta(m)$. The additional term
$2\delta^{e_a}$ for $\Delta<0$ is also at most $2\delta^{e_*}$.

For the remaining values of $m$ we take $E$ to be either the full initial segment or the empty set. For
$m\le M_{j_1}$ use the noise constraint on $E=[0,2M_a]$ and smoothness on the far remainder. Applying
\eqref{eq:allmap-K1} with $\tau=m$ and using \eqref{eq:allmap-K3} gives
\[
 \delta\Phi_x(E)+\Psi_x(\N_0\setminus E)
 \le C\delta\langle m\rangle^\alpha(1+\log\langle m\rangle)^v+2C\delta^{e_a}
 \le C\delta^{e_{j_1}}L_\delta^v+2C\delta^{e_a}.
\]
For $m=0$ we use $|h_0|\le C$ in place of \eqref{eq:allmap-K1}. For $m\ge M_{j_2}$ the smoothness
condition suffices on all indices, so put $E=\emptyset$. The same estimates with $\tau=m^{1/3}$ yield
\[
 \Psi_x(\N_0)\le Cm^{-\beta}(1+\log m)^u
 \le CM_{j_2}^{-\beta}(1+\log M_{j_2})^u
 \le C\delta^{e_{j_2}}L_\delta^u.
\]
Here $\beta>0$, so power decay absorbs any logarithmic growth. Off the critical lines $u=v=0$ and both
endpoint bounds are at most $C\delta^{e_*}$.

\emph{Critical lines.} For $m\le M_{j_1}$ and $m\ge M_{j_2}$ the additional factor $L_\delta^{1/4}$
does not change the order of the bound. Indeed, for $p=4/3$ we have $e_{j_1}>e_{j_2}=e_*$, and for
$s=4/3$ we have $e_{j_2}>e_{j_1}=e_*$. These inequalities follow from
\eqref{eq:allmap-exponent-identities}, hence
\begin{equation}\label{eq:allmap-log-absorb}
 \delta^{e_j}L_\delta^{1/4}\le C\delta^{e_*}\quad\text{for }e_j>e_*.
\end{equation}

In the main interval $M_{j_1}<m<M_{j_2}$ exactly one of $p,s$ equals $4/3$. The corresponding norm
involves fourth powers. In \eqref{eq:allmap-profiles} this gives the factor
$(1+\log(\tau_*/m^{1/3}))^{1/4}$ for $G_t$ or $(1+\log(m/\tau_*))^{1/4}$ for $H_t$. Substituting
$\tau_*$ from \eqref{eq:allmap-balance-range} expresses the logarithm in terms of the distance to an
endpoint on a logarithmic scale, namely $\log(1/z)$ for the ratio $z$ between $m$ and the relevant
endpoint, oriented so that $0<z<1$. For $p=4/3$ put $z=m/M_{j_2}$. Then $\Theta(m)=\delta^{e_{j_2}}z^R$
and the additional factor is $(1+(\rho_{j_2}/|\Delta|)\log(1/z))^{1/4}$ by
\eqref{eq:allmap-balance-range}. For $s=4/3$ put $z=M_{j_1}/m$. Then
$\Theta(m)=\delta^{e_{j_1}}z^\lambda$ and the factor is $(1+(\rho_{j_1}/|\Delta|)\log(1/z))^{1/4}$. In
both cases the exponent of $z$ is positive, since it equals $R\ge1/2$ for $p=4/3$ and $\lambda>0$ for
$s=4/3$. Denote this exponent by $\zeta$ and the positive coefficient of $\log(1/z)$ by $B$. We obtain
\[
 z^\zeta(1+B\log(1/z))^{1/4}\le C,\qquad \zeta>0,\ B>0.
\]
Thus the main interval also gives a bound of $C\delta^{e_*}$, including the additional term
$2C\delta^{e_a}$ for $\Delta<0$. This covers all $m\ge0$ with constants independent of $x$. The lemma
now follows from \eqref{eq:allmap-read-set}.
\end{proof}


\begin{thebibliography}{99}\small

\bibitem[Osi96]{Osipenko1996}
K.~Yu.~Osipenko,
Optimal recovery of periodic functions from Fourier coefficients given with an error,
\emph{J. Complexity} 12 (1996), 35--46.

\bibitem[MO02]{MagarilOsipenko2002}
G.~G.~Magaril-Il'yaev and K.~Yu.~Osipenko,
Optimal recovery of functions and their derivatives from Fourier coefficients prescribed with
an error, \emph{Sb. Math.} 193:3 (2002), 387--407,
doi:10.1070/SM2002v193n03ABEH000637.

\bibitem[MO03]{MagarilOsipenko2003}
G.~G.~Magaril-Il'yaev and K.~Yu.~Osipenko,
Optimal recovery of functions and their derivatives from inaccurate information about the
spectrum and inequalities for derivatives,
\emph{Funct. Anal. Appl.} 37:3 (2003), 203--214.

\bibitem[MO12]{MagarilOsipenko2012}
G.~G.~Magaril-Il'yaev and K.~Yu.~Osipenko,
How best to recover a function from its inaccurately given spectrum?,
\emph{Math. Notes} 92:1 (2012), 51--58.

\bibitem[MP02]{MathePereverzev2002}
P.~Math\'e and S.~V.~Pereverzev,
Stable summation of orthogonal series with noisy coefficients,
\emph{J. Approx. Theory} 118 (2002), 66--80.

\bibitem[AA69]{AbilovAgahanov1969}
V.~A.~Abilov and S.~A.~Agahanov, Approximation of differentiable functions by Fourier--Hermite sums,
\emph{Mat. Zametki} 6:1 (1969), 35--46, English translation in \emph{Math. Notes} 6:1 (1969), 479--486,
doi:10.1007/BF01450250.

\bibitem[AF98]{AmatoDeFeis1998}
U.~Amato and I.~De Feis,
Retrieving a function from Hermite-Fourier coefficients affected by noise,
\emph{Suppl. Rend. Circ. Mat. Palermo, II.\ Ser.} 52 (1998), 193--206.

\bibitem[ZL11]{ZhaoLiu2011}
Z.~Zhao and J.~Liu,
Hermite spectral and pseudospectral methods for numerical differentiation,
\emph{Appl. Numer. Math.} 61 (2011), 1322--1330.

\bibitem[Zha21]{Zhao2021}
Z.~Zhao,
A Hermite extension method for numerical differentiation,
\emph{Appl. Numer. Math.} 159 (2021), 46--60.

\bibitem[SS24]{SolodkyStasyuk2023}
S.~G.~Solodky and S.~A.~Stasyuk,
The minimal radius of Galerkin information for the problem of numerical differentiation,
\emph{J. Complexity} 81 (2024), 101787,
doi:10.1016/j.jco.2023.101787.

\bibitem[SS26]{SemenovaSolodky2026}
Y.~V.~Semenova and S.~G.~Solodky,
On optimal recovery and information complexity in numerical differentiation and summation,
\emph{J. Complexity} 92 (2026), 101975,
doi:10.1016/j.jco.2025.101975.


\bibitem[Kys25]{Kyselov2025}
M.~Kyselov,
Error analysis of truncation Legendre method for solving numerical differentiation,
\emph{J. Appl. Numer. Anal.} 3 (2025), 88--101,
doi:10.30970/ana.2025.3.88.

\bibitem[KS26]{KyselovSolodkyHermite2026}
M.~Kyselov and S.~G.~Solodky,
\emph{Numerical differentiation of functions on the real line using Hermite polynomials},
preprint, arXiv:2611.40861v1 [math.NA], 2026,
doi:10.48550/arXiv.2611.40861.

\bibitem[SV26a]{SolodkyVolynets2026}
S.~G.~Solodky and Y.~A.~Volynets,
\emph{Regularized summation of Fourier--Laguerre series in the weighted sup-norm},
J. Appl. Numer. Anal. \textbf{4} (2026), 252--273,
doi:10.30970/ana.2026.4.13.

\bibitem[SV26b]{DifLagManuscript}
S.~G.~Solodky and Y.~A.~Volynets,
\emph{Numerical differentiation of functions on the half-line in a weighted uniform metric},
preprint, arXiv:2609.23833v1 [math.NA], 2026.

\bibitem[SV26c]{HerMinCompanion}
S.~G.~Solodky and Y.~A.~Volynets,
\emph{Diagonal recovery from noisy Fourier--Hermite coefficients:
exact orders of the error}, preprint, arXiv:2610.15610v1 [math.NA], 2026.

\bibitem[SV26d]{HerRecCompanion}
S.~G.~Solodky and Y.~A.~Volynets,
\emph{Optimal recovery from inexact Fourier--Hermite coefficients: minimax error and
information complexity}, preprint, arXiv:2611.39894v1 [math.NA], 2026,
doi:10.48550/arXiv.2611.39894.

\bibitem[MR85]{MicchelliRivlin1985}
C.~A.~Micchelli and T.~J.~Rivlin,
Lectures on optimal recovery,
in: \emph{Numerical Analysis (Lancaster, 1984)}, Lecture Notes in Math. 1129,
Springer, Berlin, 1985, 21--93,
doi:10.1007/BFb0075157.

\bibitem[CDS20]{ComteDuvalSacko2020}
F.~Comte, C.~Duval, and O.~Sacko,
Optimal adaptive estimation on $\mathbb R$ or $\mathbb R_+$ of the derivatives of a density,
\emph{Math. Methods Statist.} 29 (2020), 1--31.

\bibitem[Mar84]{Markett1984}
C.~Markett,
Norm estimates for $(C,\delta)$ means of Hermite expansions and bounds for $\delta_{\mathrm{eff}}$,
\emph{Acta Math. Hungar.} 43 (1984), 187--198,
doi:10.1007/BF01958018.

\bibitem[Sze75]{Szego}
G.~Szeg\"{o}, \emph{Orthogonal Polynomials}, 4th ed.,
Colloq. Publ., Vol.~23, Amer. Math. Soc., Providence, RI, 1975.

\bibitem[MO91]{MagarilOsipenko1991}
G.~G.~Magaril-Il'yaev and K.~Yu.~Osipenko, Optimal recovery of functionals based on inaccurate data,
\emph{Mat. Zametki} 50:6 (1991), 85--93, English translation in \emph{Math. Notes} 50:6 (1991),
1274--1279, doi:10.1007/BF01158269.

\end{thebibliography}
\end{document}